\documentclass[12pt]{amsart}
\usepackage[letterpaper,top=1.08in,bottom=1.04in,hmargin=1.1in,headheight=16pt]{geometry}
\usepackage{amsmath,amsthm,amssymb,mathrsfs,mathtools,xcolor}
\usepackage{tikz}
\usepackage[bottom]{footmisc}
\usepackage{fancyhdr}
 
\AtBeginDocument{\setlength{\footskip}{30pt}}
\fancypagestyle{plain}{%
  \fancyhf{}%
  \fancyfoot[C]{\thepage}%
}
 
\fancypagestyle{myfancy}{%
  \fancyhf{}%
  \fancyhead[CE]{\scshape Polynomial Wiener--Wintner and Carleson Theorems}%
  \fancyhead[CO]{A. Fragkos and B. Krause}%
  \fancyhead[LE,RO]{\thepage}%
}

\usepackage[pagebackref,colorlinks=true,linkcolor=blue,citecolor=magenta,filecolor=magenta,urlcolor=cyan,
 pdftitle={Polynomial Wiener--Wintner and Carleson Theorems in Higher Dimensions}]{hyperref}
\makeatletter
\renewcommand*{\backref}[1]{}
\renewcommand*{\backrefalt}[4]{%
  \ifcase #1\relax
  \or
    \space (Page~#2)%
  \else
    \space (Pages~#2)%
  \fi
}
\makeatother

\mathtoolsset{showonlyrefs,showmanualtags}
\numberwithin{equation}{section}
\newtheorem{theorem}[equation]{Theorem}
\newtheorem{lemma}[equation]{Lemma}

\newtheorem{proposition}[equation]{Proposition}
\newtheorem{corollary}[equation]{Corollary}
\theoremstyle{remark}
\newtheorem{problem}{Problem}

\newcommand{\Z}{\mathbb Z}
\newcommand{\R}{\mathbb R}

\newcommand{\C}{\mathbb C}

\newcommand{\PP}{\mathcal P}
\newcommand{\V}{\mathcal V}
\newcommand{\K}{\mathcal K}
\newcommand{\D}{\mathscr D}
\newcommand{\RR}{\mathscr R}

\newcommand{\one}{\mathbf 1}
\newcommand{\av}[2]{\langle #1\rangle_{#2}}
\newcommand{\ttime}{\mathcal T}
\newcommand{\jj}{\mathcal J}
\newcommand{\GG}{\mathcal G}
\newcommand{\ccr}{\mathfrak c_r}

\DeclareMathOperator{\Spec}{Spec}

\newcommand{\headpar}[1]{\par\medskip\noindent\emph{#1}\enspace}
\begin{document}
\title[The Polynomial Carleson Theorem]{
A Calder\'{o}n-Zygmund Approach to the Discrete Polynomial Carleson and Wiener-Wintner Theorems
}
\author{Anastasios Fragkos}
\address{
Department of Mathematics,
Georgia Tech \\
686 Cherry Street, Atlanta, GA 30332-0160 USA}
\email{anastasiosfragkos@gatech.edu}

\author{Ben Krause}
\address{
Department of Mathematics,
University of Bristol \\
Beacon House, Queens Rd, Bristol BS8 1QU}
\email{ben.krause@bristol.ac.uk}

\date{\today}
\begin{abstract}
We give a common proof of $r$-variation estimates for polynomially
modulated averages and sharply truncated singular integrals on
$\Z^D$ and $\R^D$ for $1<p<\infty$ and $r>2$; these estimates
yield the discrete polynomial Carleson theorem and, by transference,
a quantitative polynomial Wiener--Wintner theorem on $\sigma$-finite
measure spaces.

The proof combines inverse theorems from additive combinatorics
with stopping times and BMO estimates, while the dependence on $r$ comes from a weak $L^2$ estimate for dyadic averages. We show that as $r\downarrow2$, this dependence is sharp (even for the unmodulated Hilbert transform), and on the order of $\sqrt{\log\frac{1}{r-2}}$. In the continuous setting, we additionally obtain at most linear dependence on the degree of the modulating polynomials, with the dependence on the variation exponent entering additively.
\end{abstract}
\maketitle

\setcounter{footnote}{0} 
 
\pagestyle{myfancy}
 
\setcounter{tocdepth}{1}
\tableofcontents

\section{Introduction}
The topic of maximally modulated singular integrals has a rich history, with the initial motivation being understanding pointwise convergence of Fourier series: one can reduce this issue to establishing norm estimates on the \emph{Carleson operator},
\begin{align}
    C_1f(x) := \sup_\lambda \big| \int_{\mathbb{R}} f(x-u) e^{2 \pi i \lambda u} \ \frac{du}{u} \big|,
\end{align}
which was accomplished by Carleson \cite{C} at the (weak) $L^2$-level, and Hunt \cite{Hunt} more generally; see also \cite{Fef} and \cite{LTh} for more modern arguments. The key feature of $C_1$ is its invariance under modulations, namely
\begin{align}
    C_1( \text{Mod}_\theta f) \equiv C_1 f, \qquad \text{Mod}_\theta g(x) := g(x) e^{2\pi i \theta x};
\end{align}
this invariance distinguishes it from the Calder\'{o}n-Zygmund paradigm, which assigns a privileged role to the zero frequency (expectation). The Carleson operator admits profound extensions: following his work on polynomial modulations of singular integrals \cite{RS}, joint with Ricci, Stein introduced the so-called \emph{polynomial Carleson operator},
\begin{align}
    C_{d,D,k} f(x) := C_{d,D} f(x) := \sup_{P \in \mathscr{P}_{d,D}} \big| \int_{\mathbb{R^D}} f(x-u) e^{2 \pi i P(u)} k(u) \ du \big|,
\end{align}
where $k$ is a suitably normalized Calder\'{o}n-Zygmund kernel,\footnote{Until we state our main results, we restrict to kernels satisfying $[k]_\sigma \leq 1$ for some $0 < \sigma \leq 1$ and $\mathfrak{c}_\infty(k)=0$, see \eqref{e:kernel} and \eqref{e:jumpkernel}} and the supremum is over all polynomials of degree $\leq d$ in dimension $D$; in particular, backed by short work \cite{S} in which he addressed the case where the class of polynomials under consideration were of the form $\{ \lambda t^2 : \lambda \}$ (in one dimension), and later work, joint with Wainger \cite{SW}, in which he addressed the more general case in which the class of polynomials vanished to degree two at the origin, Stein conjectured that $\{ C_{d,D} : d, D \geq 1\}$ were $L^p$-bounded. Analogous to the case of the Carleson operator, $C_{d,D}$ are invariant under polynomial modulations,
\begin{align}
    C_{d,D}( \text{Mod}_P f) \equiv C_{d,D} f, \qquad \text{Mod}_{P} g(x) := g(x) e^{2\pi i P(x)},
\end{align}
which distinguish them from the examples Stein was able to address, which could be studied using more elementary oscillatory integral methods. Indeed, the $L^p$ boundedness of $C_{d,D}$ remained unresolved until the last ten years, when Lie \cite{Lie} proved norm estimates when $D=1$ and $k(t) = \frac{1}{t}$, and Zorin-Kranich \cite{ZKCar} handled the more general case; subsequent work \cite{B+} offered further generalizations. The takeaway from this program was elegantly summarized by Lie \cite[p. 11]{Lie} in his \emph{heuristic symmetry principle}:
\begin{quote}
The classes of symmetries of an operator are responsible for the nature of the approach/techniques to be involved
in the analysis of its boundedness properties.\\
\end{quote}

Maximally modulated singular integrals have also been studied in the discrete context. While the $\ell^p$ boundedness of the discrete Carleson operator,
\begin{align}
    \mathcal{C}_1f(x) := \sup_\lambda \big| \sum_{n \neq 0} f(x-n) \frac{e^{2 \pi i \lambda n}}{n} \big|,
\end{align}
follows from that of $C_1$ by a transference argument, see \cite{FKMS}, the situation becomes different once higher-degree modulations are incorporated. Motivated by another question of Eli Stein, this line of inquiry was pursued by one of us \cite{KL,KR0,KR}, joint with Lacey and later Roos, to establish e.g.\ the $\ell^p$ boundedness of the discrete ``purely quadratic Carleson operator"
\begin{align}
    \sup_\lambda \big| \sum_{n \neq 0} f(x-n) \frac{e^{2 \pi i \lambda n^2}}{n} \big|,
\end{align}
in analogy to \cite{S}; a discrete analogue of \cite{SW} was more recently established in \cite{KSW}. In all of this work, the lack of modulation invariance facilitated an application of the discrete-harmonic-analytic techniques of Bourgain \cite{B0,B1,B2}, developed in his work on pointwise ergodic theory; addressing even
\begin{align}
    \mathcal{C}_2f(x) := \sup_{P \in \mathscr{P}_2} \big| \sum_{n \neq 0} f(x-n) \frac{e^{2 \pi i P(n)}}{n} \big|,
\end{align}
has remained a major open problem in the field, and has resisted considerable effort, in keeping with Lie's symmetry principle.\\

A third perspective on maximally modulated singular integrals derives from the dynamical systems setting, in particular concerning \emph{Wiener-Wintner} type theorems; below, by a \emph{measure-preserving system}, $(X,\mu,T)$, we mean a probability space, $(X,\mu)$, equipped with a measure-preserving transformation $T : X \to X$, so that
\[ \mu(T^{-1} E) = \mu(E) \text{ for all measurable } E \subset X. \]

\begin{theorem}[Wiener--Wintner Ergodic Theorem \cite{WW}]\label{t:WW}
Let $(X,\mu,T)$ be a measure-preserving system, and let $f \in L^1(X)$ be arbitrary. Then there exists a subset $X_f \subset X$ with $\mu(X_f) = 1$ so that for all $\omega \in X_f$
\[ \lim_{N\to\infty} \frac{1}{N} \sum_{n=1}^N e^{2\pi i n \theta} f(T^n \omega) \]
exists for \emph{all} $\theta \in [0,1]$.
\end{theorem}
One hint at the connection between the Wiener-Wintner Theorem and Carleson's theorem derives from the ergodic setting, in which case Bourgain established the following uniform, ``modulation invariant," estimate, see \cite[Theorem 2.2]{AssSum}: if $f\in L^2(X)$ is orthogonal to the linear span of eigenfunctions of $T$, then for almost every $\omega$
\[
 \lim_{N\to\infty}\sup_{\theta\in[0,1]}
 \Big|\frac1N\sum_{n=1}^N e^{2\pi i n\theta} f(T^n\omega)\Big|=0.
\]
The Wiener-Wintner Theorem admits many natural extensions, and is now known to accommodate polynomial phases \cite{Les}, as well as nilsequences \cite{HK}, and weights arising from certain Hardy field functions \cite{EK}; for a comprehensive discussion of the Wiener--Wintner Theorem, see Assani \cite{Ass,AssSum} and the references therein. These theorems also yield natural singular series formulations, which further connect back to the setting of modulated singular integrals; this type of argument goes back at least to the work of Lacey and Terwilleger \cite{LT}. Most relevant for our current context is the recent quantification \cite{BJT}, which established a quantitative Polynomial Wiener-Wintner Theorem for measure-preserving flows
\[ \mathbb{R} \ni t \mapsto T^t. \]
To do so, they established the following state-of-the-art estimates, from which the dynamical systems result follows by a standard transference argument of Calder\'{o}n \cite{Cal}; partial discrete analogues were previously established by the second author \cite{KWW}. To state their result, we recall the following ways to quantify oscillation: for a family $(a_t)_{t\in I}$ indexed by an ordered set, and $1\leq r<\infty$, the $r$ variation is defined
\[
 \V^r(a_t:t\in I):=\sup_{t_0<\cdots<t_L,\ t_i\in I}
 \Big(\sum_{i=1}^L |a_{t_i}-a_{t_{i-1}}|^r\Big)^{1/r}, \]
where the supremum is over finite strings (the variation on a singleton is zero), and we write $\V^\infty(a_t:t\in I)=\sup_{s<t,\ s,t\in I}|a_t-a_s|$.
\begin{theorem}[Special Case]
For each $r > 2, \ 1 < p < \infty$, and normalized Calder\'{o}n-Zygmund kernel, there exists a constant $C = C_{d,D,r,p,\sigma}$ so that the following estimates hold
\begin{align}
& \Big\| \sup_{P \in \mathscr{P}_{d,D}} \V^r\Big( \frac{1}{|\{ |u| \leq t \}|} \int_{|u| \leq t} f(x-u) e^{2 \pi i P(u)} \ du : t \Big) \Big\|_{L^p(\mathbb{R}^D)} \\
&  \qquad  + \Big\| \sup_{P \in \mathscr{P}_{d,D}} \V^r\Big( \int_{|u| > t} f(x-u) e^{2 \pi i P(u)} k(u) \ du : t \Big) \Big\|_{L^p(\mathbb{R}^D)} \leq C \|f \|_{L^p(\mathbb{R}^D)}.
\end{align}
\end{theorem}
While the proof of \cite{BJT} more closely followed the approach of \cite{ZKCar}, their approach satisfied Lie's heuristic symmetry principle.\\

In this paper, we adopt a new perspective on maximally polynomially modulated singular integrals that allow us to approach them by -- essentially -- classical Calder\'{o}n-Zygmund methods. In so doing, we are able to provide a uniform approach to the continuous and discrete formulation.

\subsection{Main Results}
We work on $G=\Z^D$ or $\R^D$; throughout, every spatial integral over $G$ or a subset thereof is taken with respect to counting measure when $G=\Z^D$ and Lebesgue measure when $G=\R^D$, and $|E|$ denotes the corresponding measure. The norm $|u|$ is Euclidean, and $|u|_\infty=\max_i|u_i|$; our set of times is
\[
 \ttime= \mathbb{Z}_{\geq 0}  \quad(G=\Z^D),\qquad
 \ttime=(0,\infty)\quad(G=\R^D).
\]
Whenever we index a family of operators, a variation or a supremum by an interval of times, that interval is understood to be intersected with $\ttime$.

Take $U$ to be $(0,1]^D$, $[-1,1]^D$ or the closed Euclidean unit ball, and write $U_t=tU\cap G$, and define
\begin{equation}\label{e:aver}
 A_t^P f(x):=\frac1{|U_t|}\int_{U_t} f(x-u) e^{2 \pi i P(u)} \,du.
\end{equation}
On $\Z^D$ we use this definition for $t\geq1$ and set $A_0^P=0$, so the forward averages at positive integer times are exactly the translates of the averages over $[N]^D$ where $[N] := \{ 1,2,\dots,N\}$; set
\[ B_r := 1 + \sqrt{\log \frac{r}{r-2}}, \qquad r > 2.\]

For the singular integral setting, let $k:G\setminus\{0\}\to\C$ be a convolution kernel. Write $[k]_\sigma, \ 0 < \sigma \leq 1$, for the least constant $C$ in the following inequalities
\begin{equation}\label{e:kernel}
 |k(u)|\leq C |u|^{-D},\qquad
 |k(u+h)-k(u)|\leq C\frac{|h|^\sigma}{|u|^{D+\sigma}}
 \quad(2|h|\leq |u|);
\end{equation}
our truncations are
\begin{equation}\label{e:sing}
 H_t^P f(x):=\int_{|u|>t} f(x-u) e^{2 \pi i P(u)} k(u) \ du .
\end{equation}
In addition to the above size and regularity condition, we also require that our convolution kernels admit a substantial amount of cancellation, which we quantify as follows:

Set $c(0)=0$ on $\Z^D$ and $c(1)=0$ on $\R^D$, and for $0 <s <1$, respectively $s < t \in \ttime$, set
\[
 c(s)=-\int_{s<|u|\leq1}k(u)\,du, \qquad c(t)-c(s):=\int_{s<|u|\leq t}k(u)\,du,\]
and
\begin{align}\label{e:jumpkernel}\ccr(k;I):=\V^r(c(t):t\in I),\quad \ccr(k):=\ccr(k;\ttime);
\end{align}
note that additive constants do not affect $\ccr(k;I)$. For odd $k$ we have $\ccr(k)=0$, while under exact annular cancellation on $\R^D$, the restriction $k_{\Z}$ to $\Z^D\setminus\{0\}$ satisfies
\[
 [k_{\Z}]_\sigma+\ccr(k_{\Z})\lesssim_{D,\sigma}[k]_\sigma.
\]
Our main theorem is as follows; see Subsection \ref{ss:asymp} for a review of $\lesssim_{p_1,p_2,\dots,p_m}$ notation.
\begin{theorem}[Variational Carleson]\label{t:main}
Let $1<p<\infty$, $2<r<\infty$ and $f\in L^p(G)$. For $F=A$ put $C_F=1$, and for $F=H$ put $C_F=[k]_\sigma+\ccr(k)<\infty$. Then
\begin{align}
 \Big\|\sup_{P\in\mathscr{P}_d}\V^r(F_t^P f:t\in\ttime)\Big\|_{\ell^p(\Z^D)}
 &\lesssim_{D,d,p,\sigma} C_F B_r\|f\|_{\ell^p(\Z^D)},\label{e:disc}\\
 \Big\|\sup_{P\in\mathscr{P}_d}\V^r(F_t^P f:t\in\ttime)\Big\|_{L^p(\R^D)}
 &\lesssim_{D,p,\sigma} C_F(d+B_r)\|f\|_{L^p(\R^D)}.\label{e:cont}
\end{align}\end{theorem}

For singular integrals, if we restrict the variation on the left to $I=[0,M]$ on $\Z^D$ or $I=[h,hM]$ on $\R^D$, we may replace $\ccr(k)$ by $\ccr(k;I)$, uniformly in dyadic $M\geq2$ and $h>0$, even when $\ccr(k)=\infty$.

The factor $B_r$ comes from the weak $L^2$ estimate for dyadic
averages in Lemma~\ref{l:binary}. It is sharp in both \eqref{e:disc}
and \eqref{e:cont} even for $k(u)=1/u$, $P=0$ and dyadic radii.
In Appendix~\ref{s:hilbertsharp} we prove the lower bound on $\Z$
(Proposition~\ref{p:hilbertsharp}) and transfer it to $\R$ by comparing
the truncations on step functions (Corollary~\ref{c:realhilbertsharp}); thus, our dependence on $B_r$ is {optimal}.

Letting $r\to\infty$ on each such interval, we obtain in particular
the discrete counterpart of Zorin-Kranich's higher-dimensional
polynomial Carleson theorem \cite{ZKCar}.

\begin{corollary}[Polynomial Carleson]\label{c:car}
Let $1<p<\infty$, let $k$ satisfy \eqref{e:kernel}, and suppose that
\[
 \mathfrak c_\infty(k)=\sup_{a<b,\ a,b\in\ttime}
 \Big|\int_{a<|u|\leq b} k(u)\,du\Big|<\infty.
\]
Then on $\Z^D$ we have
\begin{equation}\label{e:car}
 \Big\|\sup_{P\in\mathscr{P}_d}\sup_{\substack{0\leq a<b\\a,b\in\Z}}
 \Big|\sum_{a<|u|\leq b} f(x-u) e^{2 \pi i P(u)} k(u) \Big|\Big\|_{\ell^p_x(\Z^D)}
 \lesssim_{D,d,p,\sigma} ([k]_\sigma+\mathfrak c_\infty(k))\|f\|_{\ell^p}.
\end{equation}
On $\R^D$ the analogous estimate holds with a bound of the form
$\lesssim_{D,p,\sigma} d([k]_\sigma+\mathfrak c_\infty(k))$.
\end{corollary}
\begin{proof}
For $a,b\in I$ as above, each annular integral is a single increment of $H_t^P f$, so we may apply the restricted variation estimate; since $c$ has finite total variation on $I$ by \eqref{e:kernel},
\[
 \mathfrak c_\infty(k;I)\leq\ccr(k;I)
 \leq \mathfrak c_\infty(k;I)^{1-1/r}\mathfrak c_1(k;I)^{1/r}
 \longrightarrow \mathfrak c_\infty(k;I)
 \qquad(r\to\infty).
\]
As $B_r\to1$, we may let $r\to\infty$ in the bound for the restricted supremum and then let $I\uparrow\ttime$ by monotone convergence; letting $b\to\infty$ also bounds the maximally truncated tails, including the full series at $a=0$ on the lattice.
\end{proof}

Aside from the usual examples of Riesz transforms (Hilbert transform), Theorem~\ref{t:main} and Corollary~\ref{c:car} apply to $k(u)=|u|^{-D}\Omega(u/|u|)$ whenever $\Omega$ is $\sigma$-H\"older and has mean zero on the unit sphere, whether or not $\Omega$ is odd. We also remark that the condition on $\mathfrak c$ is sharp, as can be seen by testing the unmodulated singular integral on indicators of (large) boxes. 
And, under perfect annular cancellation of the kernel, namely whenever $\mathfrak{c}_\infty(k) = 0$, Riemann summation allows us
to recover the continuous estimate from \eqref{e:disc}, albeit with unspecified dependence on $d$;
the direct proof of
\eqref{e:cont} retains the additive bound $d+B_r$. We note that all constants must depend on $d$, as we may prescribe arbitrary signs for $e(P(n))$ at up to $d+1$ distinct integers using a single $P\in\mathscr{P}_d$, by interpolating the values $0$ and $1/2$.

The most interesting dynamical consequence of our main result follows directly by Calder\'{o}n's transference principle \cite{Cal} (and a standard density argument).
\begin{theorem}[Polynomial Wiener--Wintner]\label{t:ww}
Let $T_1,\ldots,T_D$ be commuting measure-preserving transformations of a $\sigma$-finite measure space $(X,\mu)$. Write $T^n=T_1^{n_1}\cdots T_D^{n_D}$ for $n_i\geq0$, and put
\[
 \Phi_N^P f(\omega):=\frac1{N^D}\sum_{n\in[N]^D}f(T^n\omega) e^{2 \pi i P(n)}.
\]
For $1<p<\infty$ and $2<r<\infty$,
\begin{equation}\label{e:ww}
 \Big\|\sup_{P\in\mathscr{P}_d}\V^r(\Phi_N^P f:N\geq1)\Big\|_{L^p(X)}
 \lesssim_{D,d,p}B_r\|f\|_{L^p(X)}.
\end{equation}
In particular, for each $f\in L^p(X)$, $1\leq p<\infty$, there exists a co-null set $X_f$ on which $\lim_{N\to\infty}\Phi_N^P f$ exists for \emph{every} real polynomial $P$, of arbitrary finite degree.
\end{theorem}

We now summarize our approach.

\subsection{Proof Outline}\label{s:outline}
We focus on the discrete case, which is (slightly) more technically demanding, and at any rate implies the continuous formulation by a Riemann summation argument; for technical ease, we will confine this discussion to the simplest one-dimensional setting, thus will address
\begin{align}
   Tf(x) := \sup_{P \in \mathscr{P}_d} \mathcal{V}^r\Big( \sum_{|n| \geq t} f(x-n) \frac{e^{2 \pi i P(n)}}{n} : t \geq 1 \Big).
\end{align}
The key change of perspective that we advocate for in this paper is that $Tf$ should be viewed, rather, as
\begin{align}
    \sup_{P \in \mathscr{P}_d} \mathcal{V}^r\Big( \sum_{|n| \geq t} \frac{(\text{Mod}_P f)(x-n)}{n} : t \geq 1 \Big),
\end{align}
i.e.\ as a Calder\'{o}n-Zygmund operator applied to modulates of a single function; our approach is accordingly much more along the lines of standard Calder\'{o}n-Zygmund style arguments.
In particular:
\begin{quote}
\qquad \qquad \qquad    \textbf{We forego the heuristic symmetry principle.}
\end{quote}
Although $T$ is invariant under polynomial modulations, we will, for each fixed $P$, give a privileged role to the zero frequency, studying the averages of $\text{Mod}_P f$ on intervals.
Specifically, we establish the good-$\lambda$ inequality, 
\begin{align}
    |\{ Tf > 3, \ M_q f \leq s_0 \}| \leq \frac{1}{100} |\{ Tf > 1\}|
\end{align}
for some $0 < s_0 < 1$ with $s_0\approx_{d,q}B_r^{-1}$, where $M_q f=(M_{\text{HL}}(|f|^q))^{1/q}$; in what follows, therefore, we will assume that $M_q f(x)$ is always small. 

With this in mind, we argue additive combinatorially. Define the class of \emph{structured atoms},
\begin{align}
    \mathcal{A} := \{ \phi_{P,J}(n) := e^{2 \pi i P(n)} \cdot \mathbf{1}_J(n) : P \in \mathscr{P}_d, \ J \text{ an interval} \};
\end{align}
convexity considerations allow us to work with intervals as opposed to arithmetic progressions, as is more common in density-increment arguments in additive combinatorics, and since $\langle f,\phi_{P,J}\rangle = \sum_{n \in J} (\text{Mod}_{-P} f)(n)$, we henceforth index the supremum by $-P$. Slightly abusing notation, we say that $P$ is in the $\delta$-spectrum of $f$ at $x$ at scale $2^j$,
\begin{align}
    P \in \text{Spec}_\delta(f,W_j(x)), \qquad W_j(x) := [x - 2^{j+3},x+2^{j+3}],
\end{align}
if there exists $J \subset W_j(x)$ so that
\begin{align}
    |\langle f, \phi_{P,J} \rangle| > \delta |W_j(x)|;
\end{align}
in the opposite case,
\[ P \notin \text{Spec}_\delta(f,W_j(x)),\]
convexity arguments yield the upper bound 
\begin{align}
    \mathcal{V}^r\Big( \sum_{|n| \geq t} \frac{(\text{Mod}_{-P} f)(x-n)}{n} : 2^{j-1} \leq t \leq 2^j \Big) \leq \text{Const} \cdot \delta^{\text{const}},
\end{align}
see Lemma \ref{l:one} below, which already provides good control over the single scale contribution; to aggregate scales, we appeal to a subtle \textbf{stopping time argument}, which will be discussed in Subsection \ref{ss:STOP} below.

To address the contribution of many scales, we pigeonhole according to the \emph{last} scale at which we see a given correlation. Working, as we may, with finitely many scales $1 \leq j \leq N$, fix $x$ and $P$, and for $i \geq 0$ set
\[
 b_i := \max \Big( \{0\} \cup \{ 1 \leq j \leq N : P \in \text{Spec}_{2^{-i}}(f,W_j(x)) \} \Big);
\]
since $M_q f(x)$ is small, $b_0=0$, the $b_i$ are non-decreasing, and, unless $f$ vanishes on $W_N(x)$, testing on a singleton shows that $b_i=N$ for all sufficiently large $i$. For each $i \geq 1$ with $b_{i-1}<b_i$, set $\delta=2^{-i}$, $a=b_{i-1}+1$ and $b=b_i$, so that
\begin{align}\label{e:Punion}
    P \in \text{Spec}_\delta(f,W_b(x)),
\end{align}
but, by the maximality of $b_{i-1}$,
\begin{align}\label{e:Pbdd}
    \sup_{a \leq j \leq b} \sup_{J \subset W_j(x)} \frac{|\langle f, \phi_{P,J} \rangle|}{|W_j(x)|} \leq 2 \delta;
\end{align}
up to this \textbf{stopping time argument}, this situation will allow us to assume that, ``generically"
\begin{align}
    \mathcal{V}^r\Big( \sum_{|n| \geq t} \frac{(\text{Mod}_{-P} f)(x-n)}{n} : 2^{a-1} \leq t \leq 2^b \Big)  \leq \text{Const} \cdot B_r \cdot \delta^{\text{const}}
\end{align}
as well.

The issue now is addressing the supremum over $\{ P \in \mathscr{P}_d\}$. The standard approach to this in the time frequency community is to organize scales, locations, and spectral data into structures called \emph{trees}, according to a variant of Fefferman's partial order. Here, we proceed slightly differently:

At height $\delta$, consider all pairs $(W,P)$, $W=W_j(x)$, $1 \leq j \leq N$, for which $P \in \text{Spec}_\delta(f,W)$. At each stage, we choose among the remaining pairs one,
\[ (K,Q), \qquad K = W_{j_K}(z), \]
for which $j_K$ is maximal, dictate that the pair
\[ (K,Q) \in \mathcal{K}_\delta \]
is a \emph{tree top}, and collect, among the remaining pairs,
\begin{align}
    \mathbf{T}(K,Q) := \Big\{ (W,P) : \sup_{\substack{V_1 \subset W \\ V_2 \subset K}} |\langle \phi_{P,V_1},\phi_{Q,V_2} \rangle| > \rho |W| \Big\}, \qquad \rho := \text{const} \cdot  \delta^{\text{const}},
\end{align}
remove the pairs in this tree, and repeat. Since each such $W$ meets $K$ and $|W| \leq |K|$, all cubes $W$ in the tree live inside $3K$.

The point of \eqref{e:Punion} is that we need only consider the tree to which $(W_b(x),P)$ was assigned. If its top is $(K,Q)$, then $j_K \geq b$, and by standard polynomial inverse theorems, see e.g.\ \cite[Appendix B]{BOOK}, there exists a unimodular constant, $\zeta$, and a rational polynomial $S$ of denominator $\leq \delta^{-\text{Const}}$, taken modulo one, so that the error in replacing 
\[ e^{2\pi i P} \longrightarrow \zeta \cdot e^{2\pi i (Q+S)}\]
on $W_j(x)$ is at most $\delta^{-\text{Const}} \cdot 2^{j-b}$. Thus, setting $L_\delta =\nobreak \lceil \text{Const} \cdot \log(2/\delta) \rceil$, we obtain
\begin{align}\label{e:closeapp}
    \sum_{j = a}^{b - L_\delta} \| e^{2 \pi i P(n)} - \zeta \cdot e^{2 \pi i \big(Q(n) + S(n) \big)} \|_{\ell^\infty_n\big(W_j(x)\big)} \leq \delta,
\end{align}
with the \emph{same} $Q+S$ and $\zeta$ throughout. In particular, the set of all such $S$, $\mathscr S_\delta$, has cardinality $\leq \delta^{-\text{Const}}$. The contribution from the final scales $b - L_\delta < j \leq b$ can be handled by single scale estimates, which finishes matters if $b-L_\delta<a$; otherwise, we focus on controlling
\begin{align}
    \mathcal{V}^r\Big( \sum_{|n| \geq t} \frac{(\text{Mod}_{-P} f)(x-n)}{n} : 2^{a-1} \leq t \leq 2^{b_*} \Big), \qquad b_* := b - L_\delta,
\end{align}
where $P$ satisfies \eqref{e:Punion} and \eqref{e:Pbdd}. By \eqref{e:closeapp}, one shows that
\begin{align}\label{e:Cjbound}
    \sup_{a \leq j \leq b_*} \sup_{V \subset W_j(x)} \frac{|\langle f,\phi_{Q+S,V} \rangle|}{|W_j(x)|} \leq 3\delta
\end{align}
as well, and moreover
\begin{align}
    &\mathcal{V}^r\Big( \sum_{|n| \geq t} \frac{(\text{Mod}_{-P} f)(x-n)}{n} : 2^{a-1} \leq t \leq 2^{b_*} \Big) \\
    & \qquad \leq 
    \mathcal{V}^r\Big( \sum_{|n| \geq t} \frac{(\text{Mod}_{-(Q+S)} f)(x-n)}{n} : 2^{a-1} \leq t \leq 2^{b_*} \Big) + \text{Const} \cdot \delta
\end{align}
which implies a pointwise bound off an exceptional set in $3K$ by \eqref{e:Cjbound} and our \textbf{stopping time argument}. The detail that we have suppressed in the above argument concerns the use of the word ``generically;" to address this issue, we appeal to BMO theory, anchored by a Carleson condition on the set of tree tops, which is strong enough to simultaneously address the contribution from each $S \in \mathscr S_\delta$. Up to this subtlety, the argument concludes by appropriately aggregating $\delta \in \{ 2^{-i} : i \geq 1 \}$.

\medskip

With the overall scheme of the proof in mind, we turn to the \textbf{stopping time argument}, the analytic core of the paper, see Proposition \ref{p:small}.

\medskip

\subsubsection{The Stopping Time Argument}\label{ss:STOP}
The task we are faced with is purely Calder\'{o}n-Zygmund in nature: we wish to show that, away from an exceptional set of exponentially small relative density, more precisely a set of relative density $\lesssim \delta^{-1/2} e^{-c u}$,\footnote{The precise choice derives from optimizing various numerological constraints} if $M_qg(x)\leq1$ and 
\begin{align}
    \sup_{a \leq j \leq b} \sup_{V \subset W_j(x)} \frac{\big|\sum_{n \in V} g(n) \big|}{|W_j(x)|} \leq 3\delta,
\end{align}
then necessarily
\begin{align}
    \mathcal{V} g := \mathcal{V}^r\Big( \sum_{|n| \geq t} \frac{g(x-n)}{n} : 2^{a-1} \leq t \leq 2^b \Big) \leq \text{Const} \cdot B_r u \cdot \delta^{\text{const}}.
\end{align}

First, a brief word of motivation: in the dynamical setting of the Wiener-Wintner Theorem, matters reduce to studying the behavior of bounded functions; the image of a bounded function under the variation is a BMO function, so we expect BMO estimates to play a role. At the level of proof strategy, the core of the good-$\lambda$ approach is the freedom to excise exceptional sets. Since we are forced to take a union bound over all elements of $\mathscr S_\delta$ -- and its analogue in higher dimensions -- distributional savings on the polynomial level are bound to be insufficiently robust. On the other hand, given BMO-type concentration, if $|\mathscr S_\delta| \leq \text{Const} \cdot \delta^{-M}$, taking $u=C_0 \log(2/\delta)$ yields the bound
\[
 |\mathscr S_\delta|e^{-cu} \leq \text{Const} \cdot 2^{-cC_0}\delta^{cC_0-M};
\]
for $C_0$ sufficiently large, we can therefore absorb both the factor of $\delta^{-1/2}$ above and the polynomial cost of summing over tree tops, at the expense of a single logarithm in the variation estimate. Crucially, for each top $(K,Q)$ and each $S$, a single exceptional set accommodates \emph{all} choices of the endpoints $a,b$.

Thus, our job is to replace our initial data, $g$, localized to an interval, $J$, with a function bounded by $\gamma := \delta^{1/2}$, so that $\mathcal{V} g$ is quite close to its replacement.

So, initiate at time $b$; since $g$ is unbiased on intervals, up to standard arguments involving shifted dyadic grids, we can choose a dyadic interval, $I$, of comparable size to $W_b(x)$, with
\[ [x-2^b,x+2^b] \subseteq I \subseteq W_b(x), \]
so that
\begin{align}
    |\langle g \rangle_I| := |\frac{1}{|I|} \sum_{n \in I} g(n)| \leq A \cdot \delta \leq A \cdot \gamma;
\end{align}
call such a cube \emph{light}. In the classical Calder\'{o}n-Zygmund approach, one would replace $g$ by its mean on $I$, and appeal to the mean-zero nature of its difference to address the contribution of the relevant operator at the appropriate scales -- but the issue here is that averaging at scales like $2^a$ only see a small part of $I$, preventing us from exploiting any global mean-zero condition.

Motivated by upcrossing arguments from martingale theory, declare an interval \emph{heavy}, if
\begin{align}
    |\langle g \rangle_I| > H \cdot \gamma, \qquad H > 2A \text{ sufficiently large},
\end{align}
and call an interval a \emph{supportive parent} if at least one of its children is heavy. Then, for any light interval, $R$, if we let $\mathcal{P}_R$ denote the maximal supportive parents contained in $R$, allowing $R$ itself, then
\begin{align}
    g_R := g \cdot \mathbf{1}_{R \smallsetminus \bigcup_{\mathcal{P}_R} B} + \sum_{B \in \mathcal{P}_R} \langle g \rangle_B \cdot \mathbf{1}_B,
\end{align}
satisfies
\begin{align}
    \|g_R\|_{\ell^\infty} \leq H \gamma, \qquad \sum_{n \in B} g(n) = \sum_{n \in B} g_R(n) \text{ for all } B \in \mathcal{P}_R.
\end{align}
The issue now is aggregating exceptional sets over the family of light intervals; ideally, we'd like a single exceptional set deriving from $R$ to accommodate many light descendants. The key observation is that if $I \subseteq R$ is light and no stopping interval $B \in \mathcal{P}_R$ properly contains $I$, then
\[ \mathcal{P}_I = \{ B \in \mathcal{P}_R : B \subseteq I \}, \qquad g_R \cdot \mathbf{1}_I = g_I; \]
in general, this fails in the opposite case, in which case we might lose the crucial equality, 
\[ \sum_{n \in I} g_R(n) \neq \sum_{n \in I} g(n).\]

To address the case where a light cube could be properly contained in some $B \in \mathcal{P}_R$, we run a ``maximalist'' selection algorithm: for each dyadic interval, $S$, let $\mathcal{L}(S)$ denote the family of maximal light subintervals of $S$, allowing $S$ itself, and initiate the following selection algorithm:

Given a ``top'' interval, $T$, at time $t=0$, set $\mathscr{R}_0(T) = \mathcal{L}(T)$. To move from time $t=m$ to time $t=m+1$, define
\begin{align}
    \mathscr{R}_{m+1}(T) = \bigcup_{R \in \mathscr{R}_m(T)} \bigcup_{B \in \mathcal{P}_R} \bigcup_{S \in \text{ch}(B)} \mathcal{L}(S),
\end{align}
and finally collect $\mathscr{R}(T) := \bigcup_{m \geq 0} \mathscr{R}_m(T)$ as the family of selected intervals, where $\text{ch}(B)$ are the two immediate dyadic children of $B$.

Given a light interval $I \subseteq T$, let $R = R(I) \in \mathscr{R}(T)$ be the smallest selected interval containing $I$; if $I$ were properly contained in some $B \in \mathcal{P}_R$, it would be contained in a child $S$ of $B$, and hence in some member of $\mathcal{L}(S)$, a strictly smaller selected interval, contradicting the minimality of $R$. Thus $g_R \cdot \mathbf{1}_I = g_I$, as desired, so e.g.\ whenever $[x-t,x+t] \subseteq I$,
\begin{align}\label{e:sameavg}
 \sum_{s \leq |n| < t} \frac{g_I(x-n)}{n}
 = \sum_{s \leq |n| < t} \frac{g_R(x-n)}{n}, \qquad 2^{a-1} \leq s < t \leq 2^b.
\end{align}
And, by appealing to upcrossing-style arguments, we obtain the packing condition
\begin{align}\label{e:packing} \sum_{R \in \mathscr{R}(T)} |R| \leq |T| + \text{Const} \cdot \gamma^{-1} \sum_{n\in T}|g(n)|.
\end{align}

To see that our maximalist selection algorithm is essentially \emph{necessary} for the above condition on the stopping intervals, recall that, for each light $I \subseteq T$, we want a selected light $R \in \mathscr{R}(T)$ that contains it so that no $B \in \mathcal{P}_R$ properly contains $I$. At time $t=0$, this forces us to select every member of $\mathscr{R}_0(T) = \mathcal{L}(T)$, since, for $I \in \mathcal{L}(T)$, the only light interval in $T$ containing $I$ is $I$ itself. In general, once we stop on $B$, \emph{each} of its children plays the role of the original top $T$. Indeed, fix $R \in \mathscr{R}_m(T)$, $B \in \mathcal{P}_R$, $S \in \text{ch}(B)$, and let $I \subseteq S$ be light. If we query whether we could choose as our selected interval some $R'$ containing $I$ and extending outside of $S$, then since $S$ is an immediate dyadic child of $B$, we would necessarily have
\[ I \subseteq S \subsetneq B \subseteq R'; \]
since $B$ is still a supportive parent, the largest supportive parent $B^*$ with $B \subseteq B^* \subseteq R'$ belongs to $\mathcal{P}_{R'}$ and properly contains $I$. Thus, for each light $I \subseteq S$, we are obliged to find our selected interval \emph{inside} $S$. Applying the argument at time $t=0$ with $S$ in place of $T$, we see that every member of $\mathcal{L}(S)$ must be selected, which, as $R$, $B$ and $S$ vary, accounts for the entire generation $\mathscr{R}_{m+1}(T)$.

Returning to \eqref{e:sameavg}, it remains to compare the increments for $g$ with those for $g_R$. Suppose first that $2^{j-1} \leq s < t \leq 2^j$ and that a stopping interval $B \in \mathcal{P}_R$ is wholly contained in the annulus $\{y : s \leq |x-y| < t\}$. Fixing $y_B \in B$, by cancellation the contribution of $B$ to the error satisfies
\begin{align*}
 \Big| \sum_{y \in B} \frac{(g-g_R)(y)}{x-y} \Big|
 &= \Big| \sum_{y \in B} (g-g_R)(y) \Big( \frac{1}{x-y}-\frac{1}{x-y_B} \Big) \Big| \\
 &\lesssim \frac{|B|}{2^j} \cdot \frac{1}{2^j} \sum_{y \in B} |g(y)|;
\end{align*}
if instead the boundary of the annulus cuts $B$, we lose the mean-zero condition, but all such $B$ live within their own length of one of the four endpoints $x \pm s$, $x \pm t$. In either case, what we'd like is that $B$ be small relative to $2^j$.

The key computation is that if $a \leq j \leq b$ and $B \in \mathcal{P}_R$ meets $[x-2^j,x+2^j]$, then necessarily $B \subseteq W_j(x)$. Indeed, since $B$ meets $I$ and cannot properly contain it, $B \subseteq I \subseteq W_b(x)$; if $j \leq i \leq b$ is minimal subject to the constraint that $B \subseteq W_i(x)$, and $B'$ is a heavy child of $B$, then
\[ H \gamma |B|/2 = H \gamma |B'| < \big| \sum_{n \in B'} g(n) \big| \leq 3\delta |W_i(x)| \leq \text{Const} \cdot \delta 2^i \]
so that $|B| \leq \text{const} \cdot \gamma 2^{i}$, and in particular if $j \leq i-1$,
\[ B \subseteq [x-2^j - |B|,x+2^j + |B|] \subseteq [x-2^i,x+2^i] \subseteq W_{i-1}(x), \]
contradicting the minimality of $i$. Thus $i=j$, giving us a gain of $\gamma$ in the above kernel estimate and confining the intervals cut by the boundary, for fixed $s,t$, to a set of relative density $\leq \text{Const} \cdot \gamma$ at scale $2^j$; we exploit this gain by H\"older's inequality.

With this in mind, up to continuity arguments involving the regularity of the pertaining kernels, we may excise an exponentially small exceptional set so that, for each selected $R$ and all intervals of scales for which $R$ was chosen,
\[ \mathcal{V} g \leq \mathcal{V} g_R + \text{Const} \cdot u \cdot \delta^{\text{const}} \leq \text{Const} \cdot B_r u \cdot \delta^{\text{const}},\]
by $\ell^{\infty} \to \text{BMO}$ estimates on $\mathcal{V}$; \eqref{e:packing} ensures that the union of these exceptional sets remains sufficiently small.\\

With this scheme in mind, we conclude our discussion by presenting some related open problems.

\subsection{Open problems}\label{s:questions}
Throughout, $1<p<\infty$, and for the two questions on ergodic
averages we take $D=1$ and $T=T_1$ in Theorem~\ref{t:ww}. For these
averages we ask for the dependence $B_r$ in \eqref{e:ww} for $2<r<\infty$,
keeping the modulation fixed throughout the variation.

\headpar{Modulation by nilsequences.}
Host and Kra \cite{HK} proved that for bounded functions on an ergodic
probability space, the Wiener--Wintner averages converge almost everywhere
simultaneously for all nilsequence weights. To ask for a quantitative
version, fix a compact nilmanifold $Y=H/\Gamma$ with a Riemannian metric,
where $H$ is a nilpotent Lie group and $\Gamma$ is a discrete cocompact
subgroup, and let $\mathcal N(Y)$ consist of the basic nilsequences
\[
 a_n=\psi(h^n y),\qquad h\in H,\quad y\in Y,\quad
 \psi:Y\to\C,\quad \|\psi\|_\infty+\operatorname{Lip}(\psi)\leq1,
\]
where $\operatorname{Lip}(\psi)$ is the Lipschitz constant of $\psi$.
\begin{problem}
With $Y$ fixed, does one have
\[
 \Big\|\sup_{a\in\mathcal N(Y)}
 \V^r\Big(\frac1N\sum_{n=1}^N a_n f(T^n\cdot):N\geq1\Big)
 \Big\|_{L^p(X)}
 \lesssim_{p,Y} B_r\|f\|_{L^p(X)}\,?
\]   
\end{problem}

\headpar{A continuous Carleson theorem for nilsequence weights.}
Keeping $Y=H/\Gamma$ and the normalization of $\psi$ above, let
$\mathcal N_{\R}(Y)$ consist of the weights
\[
 w(u)=\psi(\rho(u)y),\qquad y\in Y,
\]
where $\rho\colon(\R,+)\to H$ ranges over all continuous homomorphisms.
\begin{problem}
Under the hypotheses of Corollary~\ref{c:car} on $\R$, does one have
\[
 \Big\|\sup_{w\in\mathcal N_{\R}(Y)}\sup_{0<a<b}
 \Big|\int_{a<|u|\leq b} f(x-u) w(u)k(u)\,du\Big|
 \Big\|_{L^p_x(\R)}
 \lesssim_{p,Y,\sigma} \big([k]_\sigma+\mathfrak c_\infty(k)\big)\|f\|_p\,?
\]
\end{problem}
When $Y=\R/\Z$, the class contains $w(u)=c\,e(\xi u)$ for every
$\xi\in\R$ and some fixed $c>0$, so for $k(u)=1/u$ the estimate
includes the maximally truncated Carleson theorem.

\headpar{Prime times.}
Let $p_1<p_2<\cdots$ be the primes, and consider the averages obtained
by replacing $n$ by $p_n$ in both the modulation and the iterate.
For $P=0$ variational estimates are due to Zorin-Kranich
\cite{ZKPrimes}, while for linear phases the Wiener--Wintner theorem
on probability spaces was proved in \cite{FFKLMS}.
\begin{problem}
For each $d\geq1$, does one have
\[
 \Big\|\sup_{P\in\mathscr{P}_d}
 \V^r\Big(\frac1N\sum_{n=1}^N f(T^{p_n}\cdot) e^{2 \pi i P(p_n)}:N\geq1\Big)
 \Big\|_{L^p(X)}
 \lesssim_{d,p} B_r\|f\|_{L^p(X)}\,?
\]
\end{problem}

\subsection{AI Use Declaration}
The additive combinatorial approach is due to the authors, but Chat GPT Astra 6.3 assisted in developing the stopping time in Proposition~\ref{p:small} and was responsible for the initial argument deriving the logarithmic bound in
Lemma~\ref{l:binary}; it also produced Figure \ref{fig:boundary}.

\subsection{Notation}\label{s:notation}

\subsubsection{General notation}
We write $e(t)=e^{2\pi it}$ and $[N]=\{1,\ldots,N\}$, and denote by
$\mathscr{P}_d=\mathscr{P}_{d,D}$ the real polynomials of total degree at most $d$ in
$D$ variables. In the proof $\mathscr P$ is any nonempty finite subset
of $\mathscr{P}_d$, and all bounds are uniform in this choice.

On $G=\Z^D$ we use counting measure and $\ttime=\Z_{\geq0}$, while on
$G=\R^D$ we use Lebesgue measure and $\ttime=(0,\infty)$. Intervals of
times are intersected with $\ttime$, and $\one_E$ denotes the indicator
of $E$. For $0<|E|<\infty$ and $L>0$ we write
\begin{equation}\label{e:geometry}
 \av{g}{E}:=\frac1{|E|}\int_Eg,\qquad
 C_L(x):=\{y\in G:|x-y|_\infty\leq L\}.
\end{equation}
Here $|u|_\infty=\max_i|u_i|$, while $|u|$ is Euclidean. A rectangular
box is a product of bounded intervals of positive measure, each consisting
of consecutive integers on the lattice. For a cube $J$ we write $\ell(J)$
for its side length, counting points along a side on $\Z^D$, and form
$(2m+1)J$ by adjoining $m\ell(J)$ at each end in each coordinate.

\headpar{Scales and intervals.}
For an integer $N\geq1$ we use $j$ for a scale index and $t$ for a
radius, with
\begin{equation}\label{e:scales}
 \jj:=[N],\quad R_j:=2^j\ (0\leq j\leq N),\quad M:=R_N,
\end{equation}
and for cubes $J$,
define
\begin{align}\label{e:hJ}
 h_J:=\min\{M,\max\{1,\ell(J)\}\},
\end{align}
so that $h_J$ is the point of $[1,M]$ nearest to $\ell(J)$. For
$j\in\jj$ and $1\leq a\leq b\leq N$ we put
\begin{equation}\label{e:intervals}
 I_j:=[R_{j-1},R_j],\qquad
 I_{a,b}:=\bigcup_{j=a}^b I_j=[R_{a-1},R_b].
\end{equation}
In particular $[a,b]$ indexes scales, while $I_{a,b}$ contains all
the corresponding radii, including the common endpoints.

\subsubsection{Operators}
For $F=A$ or $H$ as in \eqref{e:aver} and \eqref{e:sing}, we absorb
the modulation into the input and use
\begin{equation}\label{e:operators}
 \begin{gathered}
 F_t:=F_t^0,\qquad g_P:=e(-P)f,\qquad
 V_Ig(x):=\V^r(F_tg(x):t\in I),\\
 Vg:=V_{[1,M]}g,\qquad Tf:=\max_{P\in\mathscr P}Vg_P .
 \end{gathered}
\end{equation}
Here $\V^r$ acts on a scalar path, while $V_I$ acts on the input of
the chosen operator family. For a scalar path $v$ and $1\leq s<\infty$
we abbreviate
\begin{equation}\label{e:path}
 S_j(v):=\sup_{t\in I_j}|v(t)|,\qquad V_j^s(v):=\V^s(v(t):t\in I_j).
\end{equation}
For $1<q<\infty$ we define the uncentered maximal operators and the
associated good set by
\begin{equation}\label{e:maximal}
 M_{\text{HL}}g(x):=\sup_{Q\ni x}\av{|g|}{Q},\quad
 M_qg:=(M_{\text{HL}}(|g|^q))^{1/q},\quad
 \GG(g):=\{M_qg\leq1\},
\end{equation}
where $Q$ ranges over cubes, so $\GG(g_P)=\GG(f)$ for all $P$.

\headpar{Atoms and local correlation.}
For a box $V$ and a cube $W$ we put
\begin{equation}\label{e:atoms}
 \phi_{P,V}:=e(P)\one_V,\qquad
 \langle f,\phi_{P,V}\rangle=\int_G f\overline{\phi_{P,V}}=\int_Vg_P.
\end{equation}
Define 
\begin{equation}\label{e:test}
 W_j(x):=C_{8R_j}(x),\qquad
 \mathbf{C}_j g(x):=\frac1{|W_j(x)|}\sup_{V\subseteq W_j(x)}\Big|\int_Vg\Big|;
\end{equation}
the letter $\mathbf{C}$ stands for correlation, and in both tests below
the supremum runs over rectangular boxes $V$ inside the indicated cube.
For $\delta>0$ the local spectrum is
\begin{equation}\label{e:spectrum}
 \Spec_\delta(f;W):=\Big\{P\in\mathscr{P}_d:
 \sup_{V\subseteq W}|\langle f,\phi_{P,V}\rangle|>\delta|W|\Big\}.
\end{equation}
In particular, $P\in\Spec_\delta(f;W_j(x))$ precisely when
$\mathbf{C}_j g_P(x)>\delta$, since both tests use the measure of the
ambient cube.

\subsubsection{Relevant constants}
Throughout the proof $1<p<\infty$, $1<q<\min(p,2)$ and $2<r<\infty$.
We separate the dependence on the degree and variation exponent from
the kernel bound by writing
\begin{equation}\label{e:cost}
 B_r=1+\sqrt{\log\frac{r}{r-2}},\qquad
 d_G:=\begin{cases}1&G=\Z^D,\\d&G=\R^D,\end{cases}
 \qquad \Lambda_G:=\begin{cases}B_r&G=\Z^D,\\d+B_r&G=\R^D.\end{cases}
\end{equation}
For $1\leq s\leq\infty$ we use the scalar path $c$ defined before
Theorem~\ref{t:main}, so 
\[ c(t)-c(a)=\int_{a<|u|\leq t}k(u)\,du\]
for $a<t$; the local versions of the constants in that theorem are defined using
\begin{equation}\label{e:kernelcost}
 \mathfrak c_s(k;I):=\V^s(c(t):t\in I),
 \quad C_{A,M}:=1,\quad C_{H,M}:=[k]_\sigma+\ccr(k;[1,M]).
\end{equation}

\headpar{Correlation thresholds and gains.}
For $0<\delta\leq1$ the threshold for comparing two phases in
\eqref{e:corr} is $\rho$, where
\begin{equation}\label{e:rho}
 q':=\frac q{q-1},\qquad \rho:=c_{D,q}\delta^{q'},\qquad
 0<c_{D,q} \ll_{D,q} 1;
\end{equation}
in particular, we choose $c_{D,q}$ sufficiently small in Lemma~\ref{l:pack}.
For the variation estimates in \S\S\ref{s:one}--\ref{s:small} we set
\begin{equation}\label{e:powers}
 \beta:=\frac1{q'},\qquad \theta:= \begin{cases} \frac{\beta}{2} & \text{ in the averaging case} \\
 \tfrac12\min\{\sigma,\beta\} & \text{ otherwise} \end{cases},
 \qquad \eta := \frac{\theta}{4D};
\end{equation}
we set
\begin{equation}\label{e:lightparams}
 \lambda_0:=\delta^{1/(2D)},\quad \gamma:=\lambda_0^D=\sqrt\delta,
 \quad \tau:=\frac{\lambda_0}{4\sqrt D},\quad A:=3(17/8)^D,
\end{equation}
and choose 
\[ H=H_D>2A \quad \text{ so that } \quad 34(3/H)^{1/D}\leq1/(4\sqrt D).\]

In comparing phases in Lemma~\ref{l:phase} we omit the last
$L_\delta$ dyadic scales, where
\begin{equation}\label{e:phasegap}
 L_\delta:=\big\lceil C_* d_G\log(2/\delta)\big\rceil
\end{equation}
and $d_G$ is as in \eqref{e:cost}. We fix $C_*$ sufficiently large
in the proof of the lemma, allowing it to depend only on $D,q$ on
$\R^D$ and on $D,d,q$ on $\Z^D$.



\subsubsection{Asymptotic notation}\label{ss:asymp}
We use $C$ and $c$ for positive constants that may change from line to
line, and write $O(Y)$ for a quantity of modulus at most $CY$. For
$X,Y\geq0$ we write $X\lesssim Y$ or $Y\gtrsim X$ if $X\leq CY$, and
$X\approx Y$ if $X\lesssim Y\lesssim X$.

Constants are absolute unless otherwise specified, and subscripts
indicate the parameters on which they may depend. Thus
$X\lesssim_\varepsilon Y$ means $X\leq C_\varepsilon Y$, where
$C_\varepsilon$ may depend on $\varepsilon$ in addition to any
parameters specified in the text. The same convention applies to
$\approx_\varepsilon$ and $O_D(Y)$, while $X\ll_D Y$ means
$X\leq c_DY$ for a sufficiently small $c_D>0$ depending only on $D$.
For instance, in Proposition~\ref{p:local} below, $C_\varepsilon$ may
depend on $\varepsilon,D,q,\sigma$ and, on the lattice alone, on $d$,
while it is uniform in $r$, $M$ and $\mathscr P$.

\section{Reduction to a good-\texorpdfstring{$\lambda$}{lambda} inequality}\label{s:reduction}

Fix $p,r$ as in Theorem~\ref{t:main} and $1<q<\min(p,2)$, and take
the scales and intervals of \eqref{e:scales} and \eqref{e:intervals}.
On $[1,M]$ we may subtract
$H_M^P f$ throughout the variation, leaving only the annuli
$t<|u|\leq M$. By homogeneity we may assume $C_{F,M}\leq1$ in \eqref{e:kernelcost}. 

For each $x$ the change of polynomial $P(u)\mapsto-P(x-u)$ permutes $\mathscr{P}_d$ independently of $t$, so
\[
 \sup_{P\in\mathscr{P}_d}\V^r(F_t^P f(x):1\leq t\leq M)
 =\sup_{P\in\mathscr{P}_d}\V^r(F_tg_P(x):1\leq t\leq M).
\]
It thus suffices to bound $Tf=\max_{P\in\mathscr P}Vg_P$ from
\eqref{e:operators} uniformly in the finite family $\mathscr P$.
Since $|g_P|=|f|$, the good set in \eqref{e:maximal} is independent
of the phase, and we use $\Lambda_G$ from \eqref{e:cost} throughout.

We deduce Theorem~\ref{t:main} from the following good-$\lambda$ inequality.

\begin{proposition}[Good-$\lambda$ inequality]\label{p:goodlambda}
For each $0<\varepsilon<1$ there exists $0<s<1$ with $s\approx_{\varepsilon}\Lambda_G^{-1}$ such that, for every $f\in L^p(G)$,
\begin{equation}\label{e:goodlambda}
 |\{Tf>3\}|\leq |\{M_qf>s\}|+\varepsilon|\{Tf>1\}|.
\end{equation}
The comparison constants may also depend on $D,q,\sigma$ and, on the lattice alone, on $d$, while $s$ is independent of $M$ and $\mathscr P$.
\end{proposition}

\begin{proof}[Proof of Theorem~\ref{t:main} assuming Proposition~\ref{p:goodlambda}]
Take $q=(1+\min(p,2))/2$ and $\varepsilon=3^{-p}/2$. Applying \eqref{e:goodlambda} to $f/\lambda$ for $\lambda>0$, we obtain
\[
 |\{Tf>3\lambda\}|\leq |\{M_qf>s\lambda\}|+\varepsilon|\{Tf>\lambda\}|.
\]
By \eqref{e:one} below, $Tf \in L^p$, so integrating against $p\lambda^{p-1}\,d\lambda$ and absorbing the last term, we obtain
\[
 (3^{-p}-\varepsilon)\|Tf\|_p^p
 \leq s^{-p}\|M_qf\|_p^p
 \lesssim_{D,p}s^{-p}\|f\|_p^p.
\]
Using $s\approx_\varepsilon\Lambda_G^{-1}$ and restoring $C_{F,M}$ yields the asserted bounds on $[1,M]$, where the restriction to $\mathscr P$ is removed by continuity in the coefficients and monotone convergence.

On $\Z^D$ the increment from $0$ to $1$ costs $O_D(C_{F,M}M_{\text{HL}}f)$, while 
on $\R^D$ dilation transfers the bound to $[h,hM]$ since $k_h(u)=h^D k(hu)$ satisfies $[k_h]_\sigma=[k]_\sigma$ and $\ccr(k_h;[1,M])=\ccr(k;[h,hM])$; the full estimates now follow by monotone convergence.
\end{proof}

\bigskip 

Thus, the remainder of the (main body of the) paper will be devoted to establishing Proposition \ref{p:goodlambda}.

\section{Estimates on one scale}
\label{s:one}
In this section and the next we work at frequency zero, with
$F_t=F_t^0$ acting on an arbitrary $g\in L^p(G)$. We retain the
normalization $C_{F,M}\leq1$ of \S\ref{s:reduction}, so the implicit
constants depend only on $D,q,\sigma$.

With the intervals of \eqref{e:intervals} and the notation of
\eqref{e:operators}, $V_{I_j}g$ measures variation on a single scale,
while $V_{I_{a,b}}g$ also allows increments joining different scales.
We use $C_L(x)$ from \eqref{e:geometry}, $W_j(x)=C_{8R_j}(x)$ from
\eqref{e:test} and the exponents $\beta,\theta,\eta$ from \eqref{e:powers}.

\subsection{Two elementary observations}
A boundary layer of thickness $h\leq R$ about a sphere or a translate of an averaging body $tU$, with radius or scale $O(R)$, has measure $O_D(hR^{D-1})$ (on the lattice assume $h\geq1$ and compare with unit cubes).
For the portion $E$ of such a layer in $C_{4R}(x)$, H\"older's
inequality yields
\[
 R^{-D}\int_E |g|
 \lesssim_D \Big(\frac{|E|}{R^D}\Big)^{1/q'} M_qg(x)
 \lesssim_D (h/R)^\beta M_qg(x),
\]
where $\beta=1/q'$ as in \eqref{e:powers}. For the averages we also
use $|U_t|\approx_D t^D$ whenever $t\in\ttime$ and $t>0$.

For the path $v(t)=F_tg(x)$ the notation in \eqref{e:path}
yields $V_j^r(v)=V_{I_j}g(x)$. We use
\begin{align}
 (V_j^2(v))^2&\leq 2S_j(v)V_j^1(v),\label{e:interp}\\
 \V^2(v(t):t\in I_{a,b})^2
 &\leq\sum_{j=a}^b \big(V_j^2(v)^2+4S_j(v)^2\big).\label{e:join}
\end{align}
The first follows by bounding one factor in the square of each increment. For the second assign times on common endpoints to just one interval, consistently from left to right. The increments within each interval are accounted for by its variation. At most two increments going between intervals have an endpoint in any one interval, and $|u-w|^2\leq2|u|^2+2|w|^2$.

The next lemma is elementary.
\begin{lemma}\label{l:one}
For $j\in\jj$,
\begin{equation}\label{e:one}
 \V^1(F_tg(x):t\in I_j)
 \lesssim_D R_j^{-D}\int_{C_{R_j}(x)}|g|.
\end{equation}
For $x\in\GG(g)$ and $0<\delta\leq1$,
\begin{equation}\label{e:gain}
 \mathbf{C}_j g(x)\leq3\delta
 \quad\Longrightarrow\quad
 \V^2(F_tg(x):t\in I_j)\lesssim\delta^{2\eta}.
\end{equation}
Moreover, for $h\in[1,M]\cap\ttime$ and $|x-z|_\infty\leq 2h$,
\begin{equation}\label{e:move}
 \V^2(F_tg(x)-F_tg(z):h\leq t\leq M)\lesssim M_qg(x).
\end{equation}
Finally, given a cube $J$, set $h_J=\min\{M,\max\{1,\ell(J)\}\}$,
so that for $x\in J$ and $z\in 3J$ we have
\begin{equation}\label{e:localize}
 \big|Vg(x)-V_{[h_J,M]}g(z)\big|
 \leq V_{[1,h_J]}(g\one_{3J})(x)+C M_qg(x).
\end{equation}
Both \eqref{e:move} and \eqref{e:localize} hold for every $1<q<\infty$.
\end{lemma}

\begin{proof}
We begin with \eqref{e:one} by noting that for the singular integrals a point leaves the region of integration at
most once as $t$ ranges over $I_j$, and then at distance comparable to
$R_j$, while, for fixed $y$, once the averaging kernel at $x-y$ is nonzero it equals $|U_t|^{-1}$ and is nonincreasing, and its size after entry on $I_j$ is $O_D(R_j^{-D})$. Integrating
the variation of the kernel against $|g|$ proves \eqref{e:one}, and the same argument applies on every interval $[a,2a]\cap\ttime$ with $a\geq1$.

For \eqref{e:gain}, fix $s<t$ in $I_j$ and consider first the singular
integral, so that we are integrating $k(x-y)g(y)$ over the annulus
$s<|x-y|\leq t$. Since our hypothesis controls integrals of $g$ over
boxes, we partition $C_{R_j}(x)$ into $O_D(\lambda_0^{-D})$ boxes of
diameter at most $\lambda_0 R_j/4$, where $\lambda_0=\delta^{1/(2D)}$
is as in \eqref{e:lightparams} and in the discrete setting we intersect each box with $\Z^D$.

On each box $B$ contained in the annulus, we freeze the kernel at some $z_B\in B$, and since $2\operatorname{diam}(B)\leq R_j/2\leq |x-z_B|$, \eqref{e:kernel} allows us to estimate
\[
 \Big|\int_B k(x-y)g(y)\,dy\Big|
 \lesssim R_j^{-D}\Big|\int_B g\Big|
 +\lambda_0^\sigma R_j^{-D}\int_B |g|.
\]
Since $B\subseteq W_j(x)$ and $\mathbf{C}_j g(x)\leq3\delta$, the first
term costs $O(\delta)$ per box and hence $O(\delta\lambda_0^{-D})
=O(\sqrt\delta)$ in all, while the second sums to $O(\lambda_0^\sigma)$
by disjointness and the fact that $M_qg(x)\leq1$. The boxes cut by the
boundary lie in a layer of thickness at most $\lambda_0 R_j/4$, so their
total contribution is $O(\lambda_0^\beta)$ by H\"older's inequality.

For averages, we estimate $A_sg(x)$ and $A_tg(x)$ separately, and the
second term above disappears since the kernels are constant on $x-U_s$
and $x-U_t$, respectively. Thus, in either case,
\[
 |F_sg(x)-F_tg(x)|
 \lesssim \sqrt\delta+\lambda_0^\sigma \cdot \mathbf{1}_{F= H} +\lambda_0^\beta
 \lesssim \lambda_0^{2\theta}=\delta^{\theta/D},
\]
and since the total variation is $O(1)$ by \eqref{e:one}, the inequality
$(\V^2)^2\leq\V^\infty\V^1$ allows us to conclude.

To see \eqref{e:move}, divide $[h,M]$ into intervals $[R,\min(2R,M)]$,
$R=2^i h<M$, $i\geq0$, and observe that on each such interval the total
variation at either point is $O(M_{\text{HL}}g(x))$, since both regions
of integration for increments lie in $C_{4R}(x)$. For $R\geq8\sqrt D h$,
compare any one increment at the two points. For each averaging set or
annulus the symmetric difference lies in layers of thickness $O_D(h)$,
costing $O((h/R)^\beta M_qg(x))$, while on the intersection of the two
annuli 
\[ |k(x-y)-k(z-y)|\lesssim R^{-D}(h/R)^\sigma.\] In particular, the $2$-variation of the difference on this interval is $O((h/R)^\theta M_qg(x))$, and summing geometrically, using total variation alone on the bounded number of remaining intervals, proves
\eqref{e:move}.

For \eqref{e:localize}, splitting increments at $h_J$ and appealing to
the triangle inequality, we obtain, since $r>2$,
\[
 \big|Vg(x)-V_{[h_J,M]}g(z)\big|
 \leq V_{[1,h_J]}g(x)
 +\V^2(F_tg(x)-F_tg(z):h_J\leq t\leq M).
\]
If $h_J<M$, then $|x-z|_\infty\leq2\ell(J)\leq2h_J$, so the second
term is $O(M_qg(x))$ by \eqref{e:move}, while for $h_J=M$ it vanishes.

To localize the first term, note that below $h_J$ the averages at $x$ use only the values of $g$ on $C_{h_J}(x)$, and for the singular integral, subtracting the constant $H_{h_J}g(x)$ from the path leaves its variation unchanged and yields the difference
\[
 H_tg(x)-H_{h_J}g(x)=\int_{t<|u|\leq h_J}k(u)g(x-u)\,du.
\]
In particular, $V_{[1,h_J]}g(x)=V_{[1,h_J]}(g\one_{3J})(x)$, since
$C_{h_J}(x)\subseteq3J$ when $h_J>1$ and both sides vanish when $h_J=1$.
\end{proof}

Since $r>2$, \eqref{e:gain} provides the following local inverse theorem at one scale: for $x\in\GG(g)$ and $0<\delta\leq1$,
\[
 V_{I_j}g(x)>C\delta^{2\eta}\quad\Longrightarrow\quad
 \mathbf{C}_j g(x)>3\delta.
\]
To treat an arbitrary interval of scales in \S\ref{s:small}, we first record a BMO estimate for the variation of a bounded input.

\subsection{The ordinary variation and BMO}
We use the weak $L^2$ bound of Proposition~\ref{p:ordinary} in its
integrated form \eqref{e:weakforms}, which under the normalization
$C_{F,M}\leq1$ reads
\begin{equation}\label{e:ordinary}
 \int_E Vv\lesssim_{D,\sigma} B_r |E|^{1/2}\|v\|_2,\qquad
 v\in L^2(G),\quad |E|<\infty .
\end{equation}

For $v$ supported on a cube $R$ of dyadic side length with $\|v\|_\infty\leq b$, the standard $L^\infty$ to $\mathrm{BMO}$ estimate reads
\[
 \av{Vv}{R}+\sup_{I\subseteq R}\av{|Vv-\av{Vv}{I}|}{I}
 \lesssim B_r b,
\]
where the supremum is over subcubes. The first term follows from \eqref{e:ordinary}, while for the second, fix $z\in I$ and compare $Vv$ on $I$ to the constant $V_{[h_I,M]}v(z)$. By \eqref{e:localize} with $q=2$ the difference in absolute value is at most $V(v\one_{3I})+Cb$. Apply \eqref{e:ordinary} on $I$ and use that the mean oscillation is at most twice the mean distance to any constant; by dyadic John--Nirenberg \cite{JN},
\begin{equation}\label{e:tail}
 |\{x\in R: Vv(x)>C B_r b\,u\}|\lesssim e^{-c u}|R|,\qquad u\geq1.
\end{equation}
This proof works for both choices of $G$.\\

We now turn to the analytic heart of the paper.
\section{A local inverse theorem for the variation}\label{s:small}

\begin{proposition}\label{p:small}
Keep the notation of \S\ref{s:one}, with $C_{F,M}\leq1$. Fix
$g\in L^p(G)$, a cube $J$, $n\in\jj$ with $R_n\leq\ell(J)$,
$0<\delta\leq1$ and $u\geq1$. There is a set
$\mathcal E\subseteq J\cap\GG(g)$ with
\begin{equation}\label{e:exceptions}
 |\mathcal E|\leq C\delta^{-1/2}e^{-cu}|J|
\end{equation}
such that for every $x\in(J\cap\GG(g))\setminus\mathcal E$ and
all integers $1\leq a\leq b\leq n$,
\begin{equation}\label{e:small}
 V_{I_{a,b}}g(x)>C B_r u\delta^\eta
 \quad\Longrightarrow\quad
 \max_{a\leq j\leq b}\mathbf{C}_j g(x)>3\delta.
\end{equation}
The constants depend only on $D,q,\sigma$.
\end{proposition}

Throughout this section we fix the data of Proposition~\ref{p:small}
and assume that $J$ meets $\GG(g)$, for otherwise the assertion is
vacuous. Call an
interval of indices $[a,b]\subseteq[1,n]$ \emph{admissible} at
$x\in J\cap\GG(g)$ if
\begin{equation}\label{e:admiss}
 \mathbf{C}_j g(x)\leq3\delta\qquad(a\leq j\leq b).
\end{equation}
Equivalently, \eqref{e:small} asks us to bound $V_{I_{a,b}}g(x)$ by $CB_ru\delta^\eta$ for all admissible intervals at $x$ outside a single exceptional set. We follow the argument outlined in Subsection \ref{ss:STOP} above:  to avoid summing \eqref{e:gain}
over arbitrarily many scales, we will construct a family $\RR$ of
cubes, with a packing estimate, and for each $R\in\RR$ a bounded
replacement $g_R$ supported on $R$. For every admissible interval at $x$ we then select a single cube $R\in\RR$ adapted to all its scales, comparing $V_{I_{a,b}}g(x)$ to $Vg_R(x)$ and an approximation error depending only on $R$ and $x$. The packing estimate will allow us to sum the exceptional sets for these two quantities only over $R\in\RR$, rather than over all admissible intervals; the family $\RR$ and the replacements are constructed independently of $x,a,b$.

\subsection{Dyadic grids}
For each $\omega\in\{0,1\}^D$ use the dyadic grid of cubes
\[
 2^i\big([0,1)^D+m+(-1)^i\omega/3\big)\cap G,
 \qquad m\in\Z^D,\quad i\in\Z,
\]
stopping at side one on the lattice. For any admissible $[a,b]$ at $x$,
at side length $8R_b$ the two sets of endpoints in each coordinate
are $8R_b/3>2R_b$ apart, so each
projection of $C_{R_b}(x)$ misses one set, giving a cube $I$ with
\begin{equation}\label{e:ins}
 C_{R_b}(x)\subseteq I\subseteq W_b(x),\qquad
 \ell(I)=8R_b,\qquad |\av{g}{I}|\leq A\delta,
 \quad A=3(17/8)^D.
\end{equation}
For the last bound use \eqref{e:admiss} at $j=b$, $|I|=(8R_b)^D$ and
$|W_b(x)|\leq(17R_b)^D$.

\subsection{Light cubes and supportive parents}\label{s:light}
In each grid take as tops the cubes $T$ of side $8R_n$ meeting $J$;
they are disjoint within each grid and lie in $17J$, which meets
$\GG(g)$, so
\[ \sum_T(|T|+\int_T|g|)\lesssim_D |J|.\] For a dyadic cube
$S$ write $\operatorname{ch}(S)$ for its immediate children, i.e.\ the
$2^D$ subcubes of side length $\ell(S)/2$ (none for a singleton).

With $A,H,\gamma,\tau$ as in \eqref{e:lightparams}, we distinguish
two classes of cubes according to their means. We call a dyadic cube $Q$
\emph{light} if $|\av{g}{Q}|\leq A\gamma$ and \emph{heavy} if
$|\av{g}{Q}|>H\gamma$; a \emph{supportive parent} is a cube $B$
with a heavy immediate child, one of which we fix and denote by $B'$.

Write $\mathcal L(S)$ for the family of maximal light subcubes of $S$,
allowing $S$ itself; in particular, $\mathcal L(S)=\{S\}$ whenever
$S$ is light. For a light cube $R$, write $\PP_R$ for the family of
maximal supportive parents contained in $R$, again allowing $R$
itself, with maximality in both families understood with respect to
inclusion. Thus $\RR_0(T):=\mathcal L(T)$ consists of the
maximal light subcubes of $T$; given $\RR_m(T)$, we take the maximal
light subcubes of every immediate child of each $B\in\PP_R$, for all
$R\in\RR_m(T)$, setting
\begin{equation}\label{e:recursion}
 \RR_{m+1}(T):=
 \bigcup_{R\in\RR_m(T)}\ \bigcup_{B\in\PP_R}\,
 \bigcup_{S\in\operatorname{ch}(B)}\mathcal L(S),
 \qquad
 \RR(T):=\bigcup_{m\geq0}\RR_m(T).
\end{equation}
Call $\RR_m(T)$ the $m$th \emph{generation} relative to $T$, where $m$
counts applications of the recursive step; write $\RR$ for the union
of the $\RR(T)$, counting grids separately.

\begin{lemma}[Packing of light cubes]\label{l:roots}
We have the following packing estimate,
\[
 \sum_{R\in\RR}|R|\lesssim_D\gamma^{-1}|J|.
\]
\end{lemma}
\begin{proof}
Fix a top $T$ and put $\Omega_m=\bigcup_{R\in\RR_m(T)}R$, so that
$\Omega_{m+1}\subseteq\Omega_m$ by \eqref{e:recursion}; we claim that each generation consists of pairwise disjoint cubes. At $m=0$ this follows from maximality; proceeding by induction, assume the claim at generation $m$, and take intersecting cubes $Q_1,Q_2\in\RR_{m+1}(T)$, where $Q_i\in\mathcal L(S_i)$,
$S_i\in\operatorname{ch}(B_i)$, $B_i\in\PP_{R_i}$ and
$R_i\in\RR_m(T)$ for $i=1,2$. As $Q_i\subseteq S_i\subsetneq B_i\subseteq R_i$, we have $R_1=R_2$ by induction, then $B_1=B_2$ by maximality, $S_1=S_2$ by disjointness of immediate children, and $Q_1=Q_2$ by maximality, completing the argument.
For $R\in\RR_m(T)$ and $B\in\PP_R$ put
\[
 E_B:=B'\setminus\bigcup_{Q\in\mathcal L(B')}Q;
\]
we claim that the integral of $|g|$ over $E_B$ captures a significant percentage of $\gamma|B|$, and that the sets $\{ E_B \}$ are disjoint. For the first point, since $B'$ is heavy and the pairwise disjoint $Q\in\mathcal L(B')$ are light,
\[
 (H-A)\gamma\,2^{-D}|B|
 <\Big|\int_{B'}g\Big|-\sum_{Q\in\mathcal L(B')}\Big|\int_Q g\Big|
 \leq\int_{E_B}|g|.
\]
For the second, note that for fixed $m$, the cubes $B\in\PP_R$, $R\in\RR_m(T)$, are pairwise disjoint, as are their immediate children; by \eqref{e:recursion}, any cube in $\RR_{m+1}(T)$ meeting $B'$ must thus have been selected
from $\mathcal L(B')$, and conversely every member of $\mathcal L(B')$ is selected. It follows that
\[
 \Omega_{m+1}\cap B'=\bigcup_{Q\in\mathcal L(B')}Q,
\]
so $E_B\subseteq\Omega_m\setminus\Omega_{m+1}$, and since the $\Omega_m$ are nested, we deduce disjointness of the $\{ E_B \}$ across all generations within $T$. Turning to our packing estimate, the zeroth generation consists of disjoint subcubes of
$T$, while the light cubes selected within the immediate children of each $B$ have total measure at most $|B|$, so
\begin{align*}
 \sum_{R\in\RR_0(T)}|R|&\leq |T|,\\
 \sum_{Q\in\RR_{m+1}(T)}|Q|&\leq
 \sum_{R\in\RR_m(T)}\sum_{B\in\PP_R}|B|,\qquad m\geq0.
\end{align*}
Since each cube in generation $m+1$ is strictly contained in a cube in generation $m$, disjointness within generations implies that no cube is selected twice; summing these estimates and using the disjointness of the $E_B$, we obtain
\[
 \sum_{R\in\RR(T)}|R|
 \leq |T|+\sum_{R\in\RR(T)}\sum_{B\in\PP_R}|B|
 \leq |T|+\frac{2^D}{(H-A)\gamma}\int_T|g|;
\]
summing over the tops and using $\gamma\leq1$ proves the lemma.
\end{proof}

\subsection{Construction of the bounded replacements.}\label{s:replacements}
Having established the packing estimate, we associate to each $R\in\RR$
(with its grid understood) a bounded function $g_R$ supported on $R$,
to which we may apply \eqref{e:tail}; in order to control the
approximation error by the regularity of the kernel, we also require
$g_R$ to preserve the integral of $g$ on each $B\in\PP_R$. Set
\begin{equation}\label{e:replacement}
 g_R:=g\one_{R\setminus\bigcup_{B\in\PP_R}B}
       +\sum_{B\in\PP_R}\av{g}{B}\one_B,
\end{equation}
so that
\begin{equation}\label{e:split}
 \|g_R\|_\infty\leq H\gamma,\qquad
 \int_B g_R=\int_B g\quad(B\in\PP_R).
\end{equation}
To see the first estimate, we argue by contradiction, supposing that some $B\in\PP_R$ were heavy, and let $\widehat B$
denote the immediate dyadic parent of $B$. Since $R$ is light,
$B\ne R$, so
\[
 B\subsetneq\widehat B\subseteq R;
\]
but $\widehat B$ would be a supportive parent, with heavy child $B$, contradicting the maximality of $B$ in $\PP_R$. Every heavy subcube of $R$ lies in a member of $\PP_R$, since its immediate parent is supportive, so off the union of the members of $\PP_R$,
the same bound follows by dyadic differentiation (or by testing on
singletons on the lattice), while the integral identity follows directly from the definition of $g_R$.

The first property in \eqref{e:split} allows us to apply \eqref{e:tail},
obtaining
\[
 |\{z\in R: Vg_R(z)>CB_ru\gamma\}|\lesssim e^{-cu}|R|,
 \qquad u\geq1,
\]
where $H=H_D$ is absorbed into the constant. These bounds will be
summed over $R\in\RR$ using Lemma~\ref{l:roots}; the second property
ensures that $\int_B(g-g_R)=0$ for each $B\in\PP_R$, so that the
approximation error can be estimated using the oscillation of the
kernel on $B$ instead of its size.

\subsection{Selection of a master light cube}
The point of the construction is to select a single, or \emph{master},
light cube throughout an admissible interval; its supportive parents
are small relative to every scale at which they meet the region of
integration.

\begin{lemma}[Master light cube]\label{l:adapted}
Fix $x\in J\cap\GG(g)$ and an interval $[a,b]$ admissible at $x$;
there exists a light cube $R\in\RR$ containing $C_{R_b}(x)$ such that,
for each $a\leq j\leq b$, every supportive parent $B$ contained in $R$
(in the same grid) and meeting $C_{R_j}(x)$ satisfies
\[
 \ell(B)\leq\tau R_j.
\]
\end{lemma}
\begin{proof}
Observe that whenever a light dyadic cube $I$ is contained in
a cube $S$ of the same grid, it is contained in a member of
$\mathcal L(S)$.

With this in mind, choose a grid and the dyadic cube $I$ provided by \eqref{e:ins};
since $b\leq n$, $I$ is contained in the unique top $T$ of that
grid containing $x$, and since $\delta\leq\gamma$, $I$ is light.
By the preceding observation, some member of
$\RR_0(T)=\mathcal L(T)$ contains $I$; we may thus choose the
smallest cube $R\in\RR(T)$ containing $I$, so that
$C_{R_b}(x)\subseteq I\subseteq R$.

Every $B\in\PP_R$ meeting $I$ is contained in $I$; otherwise,
by dyadicity, $I$ is strictly contained in $B$ and hence contained
in some immediate child $S$ of $B$. Since $I$ is light, the
preceding observation furnishes a cube $R'\in\mathcal L(S)$
containing $I$ (with $R'=S$ if $S$ is light); if $R$ belongs
to generation $m$, then by
\eqref{e:recursion}, $R'$ belongs to generation $m+1$,
contradicting the minimality of $R$ since
\[
 I\subseteq R'\subseteq S\subsetneq B\subseteq R.
\]

Since every supportive parent contained in $R$ lies in a member of
$\PP_R$, it suffices to fix $a\leq j\leq b$ and $B\in\PP_R$ meeting
$C_{R_j}(x)$; by the preceding observation,
$B\subseteq I\subseteq W_b(x)$, so we may
choose the least $i\in[j,b]$ such that $B\subseteq W_i(x)$; since
$B'$ is a heavy immediate child of $B$, testing \eqref{e:admiss} on
$B'\subseteq W_i(x)$ yields the chain of inequalities,
\[
 H\gamma(\ell(B)/2)^D<\Big|\int_{B'}g\Big|
 \leq 3\delta(17R_i)^D,\qquad
 \ell(B)\leq 34(3/H)^{1/D}\lambda_0 R_i\leq\tau R_i,
\]
where $(\delta/\gamma)^{1/D}=\lambda_0$ by \eqref{e:lightparams}.
Since $B$ meets $C_{R_j}(x)$, we have
$B\subseteq C_{R_j+\ell(B)}(x)$; if $i>j$, then
\[
 R_j+\ell(B)\leq (1+2\tau)R_{i-1}\leq 8R_{i-1},
\]
so $B\subseteq W_{i-1}(x)$, contradicting the minimality of $i$;
thus $i=j$, and $\ell(B)\leq\tau R_j$.
\end{proof}

\subsection{Comparing the variation with the bounded replacement}\label{s:boundary}
We now quantify the error in replacing $g$ by $g_R$ throughout an
admissible interval at $x$, with $R$ chosen as in Lemma~\ref{l:adapted};
the error will be bounded by a nonnegative function of $x$ depending
on $R$ but not on $[a,b]$, obtained by summing over all scales
$1\leq j\leq n$ rather than just those in the admissible interval. For $R\in\RR$ and $z\in G$, with 
\[ m_B = \int_B |g(y)| \ dy,\] put
\begin{equation}\label{e:potential}
 D_R(z):=\sum_{j=1}^n E_j(z),\qquad
 E_j(z):=\sum_{\substack{B\in\PP_R\\ \ell(B)\leq\tau R_j}}
 \Big(\frac{\ell(B)}{R_j}\Big)^\theta\frac{m_B}{R_j^D} \cdot
 \one_{B+C_{R_j}(0)}(z),
\end{equation}
where we use the Minkowski sum, 
\[ B+C_{R_j}(0)=\bigcup_{y\in B}C_{R_j}(y),\] so the indicator
restricts the sum to cubes $B$ meeting $C_{R_j}(z)$.

\begin{lemma}[Comparison with the bounded replacement]\label{l:comparison}
Let $[a,b]$ be admissible at $x\in J\cap\GG(g)$ and let $R\in\RR$
satisfy the conclusions of Lemma~\ref{l:adapted} for this interval
at $x$; then
\[
 V_{I_{a,b}}g(x)\leq Vg_R(x)+C\big(D_R(x)+D_R(x)^{1/2}\big).
\]
\end{lemma}
\begin{proof}
With $g_R$ as in \eqref{e:replacement}, Lemma~\ref{l:adapted} ensures $C_{R_b}(x)\subseteq R$, so
$V_{I_{a,b}}g(x)=V_{I_{a,b}}(g\one_R)(x)$, in the singular integral
case by upper-truncating at $R_b$, i.e.\ subtracting the respective
time-independent tails. Write $\kappa_t$ for the kernel of $F_t$ at $x$, equal to
$|U_t|^{-1}\one_{V_t}$ for averages, where $V_t=x-U_t$, and
$k(x-\cdot)\one_{V_t}$ for tails, where
$V_t=\{y\in G:|x-y|>t\}$ (the kernel vanishes off $V_t$);
for $B\in\PP_R$ set
\[
 d_B(t):=\int_G\kappa_t(y)\big(g(y)-\av{g}{B}\big)\one_B(y)\,dy,
 \qquad
 F_t(g\one_R)(x)-F_tg_R(x)=\sum_{B\in\PP_R}d_B(t).
\]
Call $B$ \emph{cut} at $t$ if $B\cap V_t$ is nonempty and
$B\not\subseteq V_t$, and put
\[
 v_B(t):=\one_{\{s:\,B\cap V_s\ne\varnothing,\,
                          B\not\subseteq V_s\}}(t)d_B(t),\qquad
 w_B(t):=\one_{\{s:\,B\subseteq V_s\}}(t)d_B(t).
\]
Then $d_B=v_B+w_B$, and we write $v=\sum_B v_B$, $w=\sum_B w_B$,
both sums absolutely convergent since $t>0$ and $\sum_B m_B\leq\int_R|g|$, so we may bound
\[ \sum_B |v_B| + |w_B| \lesssim \| \kappa_t \|_\infty \int_R |g|. \]

To estimate $v$ and $w$ on a single scale, fix $a\leq j\leq b$ and abbreviate
\[
 L:=R_j=2^j,\qquad I_j=[L/2,L].
\]

\headpar{Whole cubes.}
For averages $w_B=0$ by cancellation; for tails $w_B$ is constant
while $B\subseteq V_t$ and zero thereafter, so a change on $I_j$
requires $B\subseteq V_{L/2}$ and $B\not\subseteq V_L$.
Such $B$ meet $C_L(x)$, so $\ell(B)\leq\tau L$ by
Lemma~\ref{l:adapted}; since $\sqrt D\ell(B)\leq L/4$, by
\eqref{e:kernel} and cancellation in \eqref{e:split},
\begin{equation}\label{e:smooth}
 V_j^1(w)\lesssim\sum_{\substack{B\in\PP_R\\\ell(B)\leq\tau L}}
 \Big(\frac{\ell(B)}{L}\Big)^\sigma\frac{m_B}{L^D} \cdot
 \one_{B+C_L(0)}(x)\leq E_j(x).
\end{equation}

\headpar{Cut cubes.}
We adapt the proof of \cite[Lemma~2.1]{KZKWeighted}
(see also \cite[\S4]{JRW}, \cite[\S\S2,4]{KrauseHDO}), using
boundary-layer mass rather than counting cubes. By
Lemma~\ref{l:adapted} every cube cut on $I_j$ meets $C_L(x)$, and
its relative side length satisfies
\[ \lambda:=\ell(B)/L\leq\tau=\lambda_0/(4\sqrt D).\] For a fixed $B$ the cut times form an interval,
as in Figure~\ref{fig:boundary}(a), so restricting $d_B$ to these times
introduces at most two additional jumps. Since
$\int_B|g-\av{g}{B}|\leq2m_B$, the kernel bound used in \eqref{e:one}
yields $S_j(v_B)+V_j^1(v_B)\lesssim m_B/L^D$.

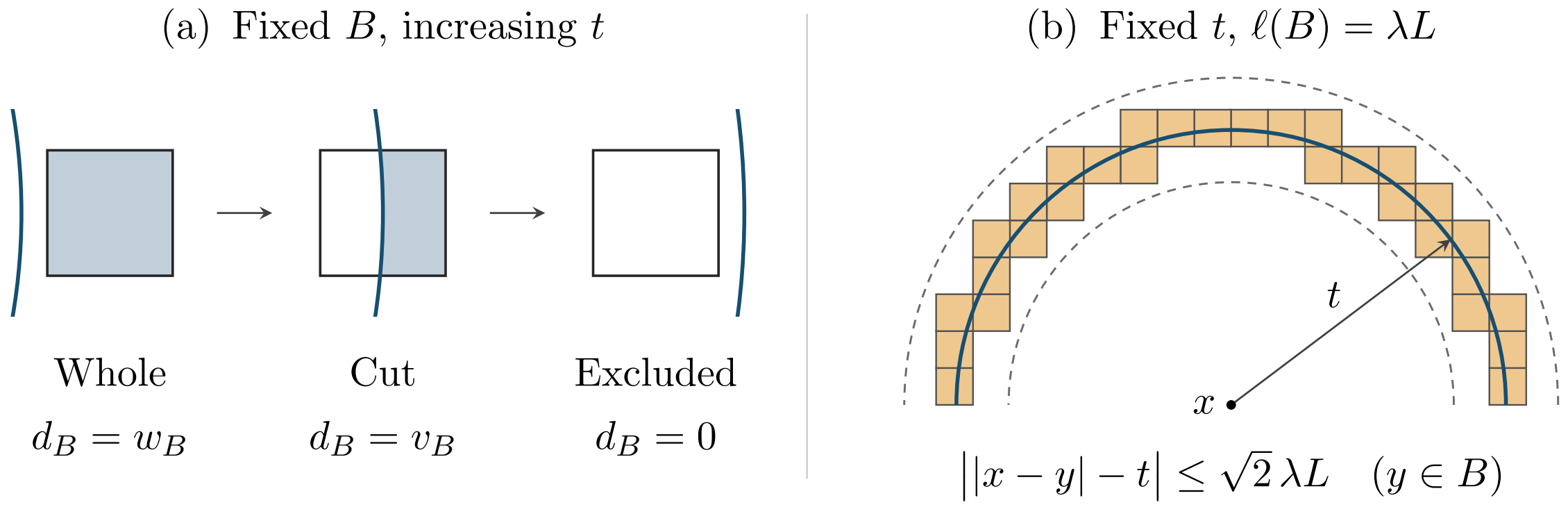
\begin{figure}[!ht]
\centering
\begingroup
\definecolor{cutink}{HTML}{174F71}
\definecolor{cutgold}{HTML}{E9B365}
\begin{tikzpicture}[x=1pt,y=1pt,font=\small,inner sep=1pt,
    boundary/.style={draw=cutink,line width=1.05pt},
    frame/.style={draw=black!85,line width=.68pt},
    limit/.style={draw=black!58,line width=.55pt,dash pattern=on 2.4pt off 2pt},
    guide/.style={draw=black!75,line width=.52pt,-stealth}]
  \path[use as bounding box] (0,0) rectangle (440,135);
  \draw[black!22,line width=.4pt] (219,6)--(219,132);
  \node at (104,128) {\textup{(a)}\enspace Fixed $B$, increasing $t$};
  \node at (334,128) {\textup{(b)}\enspace Fixed $t$, $\ell(B)=\lambda L$};
  \foreach \position/\radius in {30/164,104/188,178/212}{
    \begin{scope}[shift={(\position,78)}]
      \begin{scope}
        \clip (-17,-17) rectangle (17,17);
        \fill[cutink!27] (-17,-17) rectangle (17,17);
        \fill[white] (-188,0) circle[radius=\radius pt];
      \end{scope}
      \draw[frame] (-17,-17) rectangle (17,17);
      \begin{scope}
        \clip (-31,-28) rectangle (31,28);
        \draw[boundary] (-188,0) circle[radius=\radius pt];
      \end{scope}
    \end{scope}
  }
  \draw[guide] (59,78)--(74,78);
  \draw[guide] (133,78)--(148,78);
  \node at (30,35) {Whole};
  \node at (104,35) {Cut};
  \node at (178,35) {Excluded};
  \node at (30,17) {$d_B=w_B$};
  \node at (104,17) {$d_B=v_B$};
  \node at (178,17) {$d_B=0$};
  \begin{scope}[shift={(334,26)},x=10pt,y=10pt]
    \foreach \rad in {6.035786,8.864214}
      \draw[limit] (\rad,0) arc[start angle=0,end angle=180,radius=\rad*10pt];
    \foreach \sign in {-1,1}{
      \begin{scope}[xscale=\sign]
        \foreach \a/\b in {0/7,1/7,2/6,2/7,3/6,4/5,4/6,5/4,
                           5/5,6/2,6/3,6/4,7/0,7/1,7/2}
          \draw[fill=cutgold!72,draw=black!68,line width=.45pt]
              (\a,\b) rectangle ++(1,1);
      \end{scope}
    }
    \draw[boundary] (7.45,0) arc[start angle=0,end angle=180,radius=74.5pt];
    \draw[guide] (0,0)--(37:74.5pt) node[pos=.54,above left=1pt] {$t$};
    \fill (0,0) circle[radius=1.3pt] node[left=3pt] {$x$};

  \end{scope}
  \node at (334,7)
    {$\big||x-y|-t\big|\leq\sqrt{2}\,\lambda L\quad (y\in B)$};
\end{tikzpicture}
\endgroup
\caption{For the tail $V_t=\{y:|x-y|>t\}$ in the plane, the shading in
(a) marks $B\cap V_t$ as $t$ increases. In (b) every shaded square is
cut at the same radius $t$, so each of its points lies within
$\sqrt{2}\,\ell(B)$ of the circle.}\label{fig:boundary}
\end{figure}

In view of \eqref{e:join}, we would like to show that
$S_j(v)^2+V_j^2(v)^2\lesssim E_j(x)$, and it is here that we use
both parts of Figure~\ref{fig:boundary}. For fixed $B$ we have just
seen that we can sum the increments of $v_B$ absolutely, but the
resulting bound $m_B/L^D$ is missing the factor $\lambda^\theta$
in \eqref{e:potential}. For fixed $t$, on the other hand, the
thinness of the boundary layer provides a gain of $\lambda^\beta$
when we sum over the cut cubes of side $\lambda L$. Since
$\beta>\theta$, in applying Cauchy--Schwarz to the square of each
increment we can afford a weight $\lambda^{-\theta}$ in the factor
we estimate at the two endpoints, leaving precisely $\lambda^\theta$ in the factor we sum by total variation.

The details are as follows:

For each $B\in\PP_R$ put
\[
 \omega_B:=\Big(\frac{\ell(B)}{L}\Big)^\theta;\]
we first show that
\begin{equation}\label{e:weighted-endpoint}
 \sum_{B\in\PP_R}\omega_B^{-1}|v_B(t)|
 \lesssim 1
 \qquad(t\in I_j).
\end{equation}
To do so, fix $t\in I_j$, and for each dyadic $\lambda\leq\tau$ put
\[
E_\lambda:=\bigcup_{\substack{B\in\PP_R,\ \ell(B)=\lambda L\\
 B\text{ is cut at }t}}B,
\]
so that $E_\lambda$ lies in a layer of measure $O_D(\lambda L^D)$
inside $C_{2L}(x)$, as in Figure~\ref{fig:boundary}(b).
By disjointness, H\"older, and the bound $M_qg(x)\leq1$, we have
\begin{align*}
 \sum_{B\in\PP_R} \omega_B^{-1} |v_B(t)|
 &\lesssim L^{-D}\sum_{\lambda\leq\tau}\lambda^{-\theta}
 \int_{E_\lambda}|g|\\
 &\lesssim L^{-D}\|g\one_{C_{2L}(x)}\|_q
 \sum_{\lambda\leq\tau}\lambda^{-\theta}(\lambda L^D)^\beta
 \lesssim1,
\end{align*}
where we have used that $\beta>\theta$. Now, since $v(t)=\sum_{B\in\PP_R}v_B(t)$, by Cauchy--Schwarz
we bound
\begin{align*}
 |v(t)|^2
 &\leq
 \Big(\sum_{B\in\PP_R}|v_B(t)|\Big)^2\\
 &\leq
 \Big(\sum_{B\in\PP_R}\omega_B^{-1}|v_B(t)|\Big)
 \Big(\sum_{B\in\PP_R}\omega_B|v_B(t)|\Big)\\
 &\lesssim
 \sum_{B\in\PP_R}\omega_B|v_B(t)|,
\end{align*}
and taking the supremum over $t\in I_j$ yields
\[
 S_j(v)^2\lesssim
 \sum_{B\in\PP_R}\omega_B S_j(v_B) \lesssim E_j(x).
\]

To estimate the variation, for any two times
$s<t$ in $I_j$ put
\[
 \Delta_{s,t}v_B:=v_B(t)-v_B(s),\qquad
 \Delta_{s,t}v:=v(t)-v(s)
   =\sum_{B\in\PP_R}\Delta_{s,t}v_B.
\]
By the triangle inequality and \eqref{e:weighted-endpoint} applied
at $s$ and $t$,
\[
 \sum_{B\in\PP_R}\omega_B^{-1}
       |\Delta_{s,t}v_B|
 \leq
 \sum_{B\in\PP_R}\omega_B^{-1}
       \big(|v_B(t)|+|v_B(s)|\big)
 \lesssim 1.
\]
Consequently, another application of Cauchy--Schwarz
yields the analogous estimate
\begin{align*}
 |\Delta_{s,t}v|^2
 &\leq
 \Big(\sum_{B\in\PP_R}\omega_B^{-1}
             |\Delta_{s,t}v_B|\Big)
 \Big(\sum_{B\in\PP_R}\omega_B
             |\Delta_{s,t}v_B|\Big)\\
 &\lesssim
 \sum_{B\in\PP_R}\omega_B|\Delta_{s,t}v_B|;
\end{align*}
in particular, for any finite increasing sequence
$t_0<\cdots<t_K$ of times in $I_j$, we have
\begin{align*}
 \sum_{k=1}^K|\Delta_{t_{k-1},t_k}v|^2
 &\lesssim
 \sum_{B\in\PP_R}\omega_B
 \sum_{k=1}^K|\Delta_{t_{k-1},t_k}v_B|\\
 &\leq
 \sum_{B\in\PP_R}\omega_B V_j^1(v_B) \lesssim E_j(x);
\end{align*}
taking the supremum over all such sequences yields
the corresponding estimate for $V_j^2(v)^2$.

Combining the two estimates,
we obtain
\begin{equation}\label{e:weighted}
 S_j(v)^2+V_j^2(v)^2
 \lesssim
 \sum_{B\in\PP_R}
 \Big(\frac{\ell(B)}{L}\Big)^\theta
 \big(S_j(v_B)+V_j^1(v_B)\big)
 \lesssim E_j(x).
\end{equation}
We emphasize that in the last inequality, only cubes which are cut at some time in $I_j$ contribute to the sum; each such cube meets $C_L(x)$ and
satisfies $\ell(B)\leq\tau L$ by
Lemma~\ref{l:adapted}, so its contribution is
accounted for in the definition of $E_j(x)$
in \eqref{e:potential}.
Combining \eqref{e:weighted} with \eqref{e:join}, we bound
\[ \V^2(v(t):t\in I_{a,b})\lesssim D_R(x)^{1/2},\]
while summing \eqref{e:smooth} similarly exhibits 
\[ \V^1(w(t):t\in I_{a,b})\lesssim D_R(x);\]
since $r>2$ the result follows by subadditivity of the variation.
\end{proof}

With the above steps in hand, we turn to the proof of Proposition \ref{p:small}.

\subsection{Exceptional sets and conclusion}
\begin{proof}[Proof of Proposition~\ref{p:small}]
The family $\RR$, the functions $g_R$, and the error functions $D_R$
are independent of the choice of admissible interval. The exponential
estimate for $Vg_R$ was obtained in \S\ref{s:replacements}; it remains to establish the
corresponding estimate for $D_R$ and to sum the exceptional sets using
Lemma~\ref{l:roots}.
We claim that for each $R\in\RR$ and $E\subseteq R\cap\GG(g)$ of
positive measure,
\begin{equation}\label{e:dual}
 \int_E D_R\lesssim\tau^\theta\int_R |g|M_{\text{HL}}\one_E
 \lesssim\tau^\theta|E|\Big(1+\log\frac{|R|}{|E|}\Big).
\end{equation}
Indeed, for $B\in\PP_R$ with $\ell(B)\leq\tau R_j$ we have $B+C_{R_j}(0)\subseteq
C_{2R_j}(y)$ for every $y\in B$, so
\[
 \frac{|E\cap(B+C_{R_j}(0))|}{R_j^D}\lesssim \inf_{y \in B} M_{\text{HL}}\one_E(y).
\]
By \eqref{e:potential} and this estimate,
\begin{align*}
 \int_E D_R
 &=\sum_{B\in\PP_R}\sum_{j:\,\ell(B)\leq\tau R_j}
 \Big(\frac{\ell(B)}{R_j}\Big)^\theta
 \frac{m_B}{R_j^D}|E\cap(B+C_{R_j}(0))|\\
 &\lesssim\sum_{B\in\PP_R}
 \Big(\sum_{j:\,\ell(B)\leq\tau R_j}
 \Big(\frac{\ell(B)}{R_j}\Big)^\theta\Big)\int_B|g|M_{\text{HL}}\one_E
 \lesssim\tau^\theta\int_R|g|M_{\text{HL}}\one_E,
\end{align*}
where the last inequality follows from geometric summation in $j$
and disjointness of the $B$.

For the second inequality in \eqref{e:dual}, since $M_qg\leq1$ on
$E\subseteq R$, we have $\int_R|g|\leq|R|$ and
$M_{\text{HL}}(|g|\one_R)\leq1$ on $E$; the Fefferman--Stein weighted weak
$(1,1)$ inequality for the maximal operator yields, for $0<v<1$,
\[
 \int_{R\cap\{M_{\text{HL}}\one_E>v\}}|g|
 \lesssim v^{-1}\int_E M_{\text{HL}}(|g|\one_R)\leq v^{-1}|E|;
\]
combining this with the bound $|R|$ and integrating in $v$, we obtain
\[
 \int_R|g|M_{\text{HL}}\one_E
 =\int_0^1\int_{R\cap\{M_{\text{HL}}\one_E>v\}}|g|\,dv
 \lesssim\int_0^1\min\{|R|,|E|/v\}\,dv
 =|E|\Big(1+\log\frac{|R|}{|E|}\Big),
\]
as claimed.

For each $R\in\RR$ put
\[
 \begin{aligned}
 E_R^1&:=\{z\in R\cap\GG(g):D_R(z)>u\tau^\theta\},\\
 E_R^2&:=\{z\in R\cap\GG(g):Vg_R(z)>C B_r u\gamma\},\\
 \mathcal E_R&:=E_R^1\cup E_R^2.
 \end{aligned}
\]
If $|E_R^1|>0$, applying \eqref{e:dual} with $E=E_R^1$ yields the bound
\[ u\lesssim1+\log(|R|/|E_R^1|) \qquad \Rightarrow \qquad |E_R^1|\lesssim e^{-cu}|R|,\]
and the estimate for $Vg_R$ in \S\ref{s:replacements} allows us to estimate
\[ |E_R^2|\lesssim e^{-cu}|R|;\]
consolidating, we bound
\[ |\mathcal E_R|\leq |E_R^1|+|E_R^2|\lesssim e^{-cu}|R|.\]
By Lemma~\ref{l:roots}, $\mathcal E:=J\cap\bigcup_{R\in\RR}\mathcal E_R$
satisfies \eqref{e:exceptions}.

For $x\in(J\cap\GG(g))\setminus\mathcal E$ and any admissible
$[a,b]$, choose $R$ by Lemma~\ref{l:adapted}, so $x\in R$ and
$x\notin\mathcal E_R$. By Lemma~\ref{l:comparison},
\[
 V_{I_{a,b}}g(x)\lesssim B_r u\gamma+u\tau^\theta+
 u^{1/2}\tau^{\theta/2}\lesssim B_r u\delta^\eta,
\]
since $\tau^{\theta/2}\leq\lambda_0^{\theta/2}=\delta^\eta$, $\gamma\leq\delta^\eta$
and $u,B_r\geq1$. This proves \eqref{e:small} simultaneously for
all intervals.
\end{proof}

\section{Oscillatory considerations}\label{s:oscillatory}
\subsection{The local spectrum and the stopping cubes}\label{s:selection}
We now apply the estimates of \S\S\ref{s:one}--\ref{s:small} to
$g_P=e(-P)f$. Since $|g_P|=|f|$, the good set $\GG(g_P)=\GG(f)$ is
independent of $P$, but the exceptional set in Proposition~\ref{p:small}
may depend on $P$. We use the local spectrum to select the phases
for which we shall need an exceptional set.

\headpar{The atoms.}
The atom in \eqref{e:atoms} is supported on a box $J\subseteq W$,
while the threshold in \eqref{e:spectrum} is proportional to $|W|$.
If $W$ meets $\GG(f)$, then
\[
 \delta|W|<|\langle f,\phi_{P,J}\rangle|
 \leq |J|^{1/q'}|W|^{1/q}
 \quad\Longrightarrow\quad |J|>\delta^{q'}|W|.
\]
In particular, by \eqref{e:test} and \eqref{e:spectrum},
\begin{equation}\label{e:testequiv}
 P\in\Spec_\delta(f;W_j(x))\quad\Longleftrightarrow\quad
 \mathbf{C}_j g_P(x)>\delta;
\end{equation}
for $g=g_P$ we may therefore rewrite \eqref{e:small} as
\[
 V_{I_{a,b}}g_P(x)>C B_r u\delta^\eta
 \quad\Longrightarrow\quad
 P\in\bigcup_{j=a}^b\Spec_{3\delta}(f;W_j(x)).
\]

\headpar{Stopping cubes and trees.}
Fix a cube $J$ and $0<\delta\leq1$, and let $n\in\jj$ be such that $R_n\leq\ell(J)$. The point here is that we have to sum the volumes of the selected cubes over \emph{all} scales, with only local $L^q$ control on $f$. Our argument is similar in spirit to the energy argument of Lacey and Thiele \cite{LTh}, although here, rather than appealing to strong disjointness, we \emph{impose} a non-correlation condition between the atoms associated to the tops of distinct trees in the course of the selection itself. We emphasize that in both the selection of the tree tops and the proof of Lemma~\ref{l:pack} below, we make no use of the fact that the phases are polynomial.

Initiate with $\K_\delta=\varnothing$; the pairs to be considered are exactly
\begin{equation}\label{e:candidates}
 (W,P),\quad W=W_j(x),\quad x\in J\cap\GG(f),\quad
 1\leq j\leq n,\quad P\in\mathscr P\cap\Spec_\delta(f;W).
\end{equation}
We record the ambient cube and the polynomial; the box on which the correlation was large will be chosen only in the proof of Lemma~\ref{l:pack}.

With $\rho$ as in \eqref{e:rho}, choose among the remaining
pairs one, say $(K,Q)$ with $K=W_{j_K}(z)$, for which $j_K$
is maximal, breaking ties arbitrarily. We call $K$ a stopping cube
and enter $(K,Q)$ in the family $\K_\delta$ of tops. The \emph{tree}
with top $(K,Q)$ is
\[
 \mathbf{T}(K,Q):=\{(W,P):(W,P)\text{ is assigned to }(K,Q)\},
\]
where we assign to $(K,Q)$ every remaining pair $(W,P)$ for which
\begin{equation}\label{e:corr}
 \sup_{V\subseteq W\cap K}\Big|\int_V e(P(y)-Q(y))\,dy\Big|>\rho|W|,
\end{equation}
where the empty supremum is zero. Note that the left hand side is precisely
\[
 \sup_{V_1\subseteq W,\ V_2\subseteq K}
 |\langle\phi_{P,V_1},\phi_{Q,V_2}\rangle|.
\]
Taking $V=K$ shows that $(K,Q)\in\mathbf{T}(K,Q)$, and we remove
all pairs in this tree and repeat until none remain.

In particular, the trees partition the original pairs, and for every $(W,P)\in\mathbf{T}(K,Q)$ we have
\begin{equation}\label{e:cover}
 |W|\leq |K|,\qquad W\cap K\ne\varnothing,\qquad W\subseteq 3K.
\end{equation}
Note that if $P=Q$ and $W\subseteq K$, then \eqref{e:corr} holds upon taking $V=W$; however, distinct polynomials associated with the same cube need not satisfy \eqref{e:corr}, so the stopping cubes in the following packing estimate are counted with multiplicity.

\begin{lemma}[Local large sieve]\label{l:pack}
The selection terminates after finitely many steps, and for every cube $I$,
\begin{equation}\label{e:pack}
 \sum_{\substack{(K,Q)\in\K_\delta\\ K\subseteq I}} |K|
 \lesssim_{D,q}\delta^{-q'}|I|.
\end{equation}
In particular, $\sum_{(K,Q)\in\K_\delta}|K|\lesssim_{D,q}\delta^{-q'}|J|$.
\end{lemma}
\begin{proof}
Work with any finite initial selection and put
\[
 S_I:=\sum_{K\subseteq I}|K|,\qquad B:=\sup_I S_I/|I|.
\]
For each $(K,Q)$ choose $V_{K,Q}\subseteq K$ with $|\langle f,\phi_{Q,V_{K,Q}}\rangle|>\delta |K|$, set 
\[ L=(2/\delta)^{1/(q-1)}, \qquad w=f\one_{\{|f|\leq L\}},\] noting that since $K$ meets $\GG(f)$,
\[
 \int_K |f-w|\leq L^{1-q}\int_K |f|^q\leq\tfrac12\delta|K|.
\]
For $S_I>0$ collect 
\[ h_I=\sum_{K\subseteq I}a_{K,Q}\phi_{Q,V_{K,Q}}, \qquad a_{K,Q} = \frac{\langle w,\phi_{Q,V_{K,Q}}\rangle}{|\langle w,\phi_{Q,V_{K,Q}}\rangle|},\]
so that the terms in $\langle w,h_I\rangle$ are positive. As $I$ also meets $\GG(f)$, Cauchy--Schwarz yields
\[
 \tfrac14\delta^2 S_I^2\leq|\langle w,h_I\rangle|^2
 \leq L^{2-q}|I|\|h_I\|_2^2 .
\]
We now expand the square, fixing the earlier of two tops, say $(K,Q)$: for any later top $(W,P)$ with $W\cap K\ne\varnothing$ we have $W\subseteq3K$, and the corresponding inner product has modulus at most $\rho |W|$, for otherwise $(W,P)$ would have been removed with $\mathbf{T}(K,Q)$. Consequently, we may bound
\[
 \|h_I\|_2^2\leq S_I+2\rho\sum_{K\subseteq I}S_{3K}
 \leq (1+2\cdot 3^D\rho B)S_I;
\]
dividing by $|I|S_I$ and taking the supremum yields the bound
\[
 B\leq4\delta^{-2}L^{2-q}(1+2\cdot3^D\rho B),
\]
and since 
\[ \delta^{-2}L^{2-q}=2^{(2-q)/(q-1)}\delta^{-q'},\] 
choosing $c_{D,q}$ small enough allows us to assume that the coefficient of $B$ on the right is at most $1/2$. Since the initial selection was finite, this term may be absorbed. And, since $R_1=2$ and $R_n\leq\ell(J)$, each selected cube has measure at least $32^D$ and lies in $17J$, so after $m$ selections we have
\[
 32^D m\leq S_{17J}\lesssim_{D,q}\delta^{-q'}|J|,
\]
which forces the selection to terminate.
\end{proof}

\subsection{A local inverse theorem for two atoms}\label{s:phase}

Suppose $(W_b(x),P)$ belongs to the tree with top $(K,Q)$; the large inner product in \eqref{e:corr} is witnessed on a subbox
of $W_b(x)$, which need not contain $x$. We need to compare the
phases near $x$ at every smaller scale; to do so, we appeal to well-known inverse theorems for polynomial phases.

\begin{lemma}\label{l:phase}
With $L_\delta$ as in \eqref{e:phasegap}, one can choose a finite set
$\mathscr S_\delta\subset\mathscr{P}_d$ of rational polynomials, independently
of the centers, the scales, and $f$, such that
\[
 \mathscr S_\delta=\{0\}\quad(G=\R^D),\qquad
 |\mathscr S_\delta|\lesssim_{D,d,q}\delta^{-C_{D,d,q}}\quad(G=\Z^D),
\]
and if $(W_b(x),P)\in\mathbf{T}(K,Q)$, there exist $S\in\mathscr S_\delta$ and $|\zeta|=1$ so that
\begin{equation}\label{e:phase}
 \sum_{\substack{j\in\jj\\\ j\leq b-L_\delta}}
 \|e(-P)-\zeta e(-Q -S)\|_{L^\infty(W_j(x))}\leq\delta .
\end{equation}
\end{lemma}

\begin{proof}
Write $W=W_b(x)$, $L=\ell(W)$ and $F=P-Q$, and take the box $V$
from \eqref{e:corr}, so $|\int_Ve(F)|>\rho|W|$. We claim that
for some $S\in\mathscr S_\delta$ and real polynomial $E$ we have
\[
 e(F)=e(S+E)\quad\text{on }W,\qquad
 L\|\nabla E\|_\infty\leq A_\delta,
 \qquad
 A_\delta=
 \begin{cases}
 (C_D/\rho)^{C_Dd}&\text{if }G=\R^D,\\
 C_{D,d}\rho^{-C_{D,d}}&\text{if }G=\Z^D,
 \end{cases}
\]
where the gradient is estimated on the real cube
$x+[-8R_b,8R_b]^D$ in either case.

Indeed, for $G=\R^D$ take $S=0$ and $E=F$ by
\cite[Proposition~B.13]{BOOK}, after rescaling and translating a point
of $V$ to the origin; we record the dependence on $d$ in
Appendix~\ref{s:degree}.

For $G=\Z^D$ write $W=a+[L]^D$, $a\in\Z^D$;
\cite[Theorem~B.15]{BOOK}, applied on $V-a$ with ambient side length
$L$, allows us to write
\[
 F(a+t)=E(a+t)+\sum_{1\leq|\nu|\leq d}\frac{b_\nu}{l}t^\nu,
 \qquad b_\nu\in\Z,\quad 1\leq l\leq A_\delta,\quad l\in\Z,
\]
where the coefficient of $t^\nu$ in $E(a+t)$, $\nu\ne0$, is
$O_{D,d}(\rho^{-C_{D,d}}L^{-|\nu|})$; in the bounded-scale alternative
take $l=1$ and round the coefficients. In particular
$L\|\nabla E\|_\infty\leq A_\delta$, with sufficiently large constants.
Take $\mathscr S_\delta$ to consist of polynomials of degree at most $d$
with coefficients in $\{0,1/l,\ldots,(l-1)/l\}$ for
$1\leq l\leq A_\delta$; since $a$ is integral, reducing the coefficients of $F-E$ modulo one produces $S\in\mathscr S_\delta$ with $e(F)=e(S+E)$ on $\Z^D$. The number of choices is
$O(A_\delta^{1+\binom{D+d}{d}})$, proving the claim and the asserted
bound for $|\mathscr S_\delta|$.

In either case take $\zeta=e(-E(x))$; by the gradient estimate,
for $j\leq b$ we have
\[
 \|e(-P)-\zeta e(-Q-S)\|_{L^\infty(W_j(x))}
 \lesssim_D A_\delta 2^{j-b}.
\]
By \eqref{e:rho}, $\log(A_\delta/\delta)\lesssim d_G\log(2/\delta)$,
where the implicit constant depends only on $D,q$ and, on the lattice
alone, on $d$; choosing $C_*$ sufficiently large in \eqref{e:phasegap} ensures $A_\delta 2^{-L_\delta}\ll_D\delta$, so summing geometrically over $j\leq b-L_\delta$ proves \eqref{e:phase}.
\end{proof}

The following section sees the conclusion of our main argument.

\section{Proof of the good-\texorpdfstring{$\lambda$}{lambda} inequality}\label{s:assembly}

We first control the variation below the side length of $J$ on $J\cap\GG(f)$, retaining the normalization of \S\ref{s:reduction}. Constants may depend on $D,q,\sigma$ and, only on the lattice, on $d$.

\begin{proposition}[Local variation estimate]\label{p:local}
For each $\varepsilon>0$ there exists a constant $0 < C_\varepsilon < \infty$ so that for every cube $J$ and every $n\in\jj$ with $R_n\leq\ell(J)$,
\begin{equation}\label{e:local}
 \Big|\Big\{x\in J\cap\GG(f):\max_{P\in\mathscr P}
 V_{I_{1,n}}g_P(x)>C_\varepsilon\Lambda_G\Big\}\Big|
 \leq\varepsilon |J|.
\end{equation}
\end{proposition}
The difficulty in applying Proposition~\ref{p:small} directly to each
$g_P$ is that we cannot afford to sum the exceptional measures over
$P\in\mathscr P$. To see how the trees enter the argument, suppose
that for some $x\in J\cap\GG(f)$ and $P\in\mathscr P$ we have
$\mathbf C_jg_P(x)\leq2\delta$ throughout an interval of scales $[a,b]$,
but $\mathbf C_bg_P(x)>\delta$. The \emph{lower} bound at $b$ places
$(W_b(x),P)$ in a tree with top $(K,Q)$, allowing us, after treating the
last $L_\delta$ scales separately, to approximate $g_P$ by a \emph{single}
unimodular multiple of $g_{Q+S}$ on all the remaining scales. The
\emph{upper} bound passes to $g_{Q+S}$ with $2\delta$ replaced by
$3\delta$, so that one application of Proposition~\ref{p:small}
suffices for the entire remaining interval; we will therefore excise the exceptional sets associated to the tops $(K,Q)$ and the possible corrections $S$ before fixing $x$ and $P$, and then pigeonhole the scales so that each dyadic $\delta$ occurs at most once.

\begin{proof}
For each $i\geq0$, set $\delta=2^{-i}$ and collect all pairs
\[
 (W_j(x),P),\qquad x\in J\cap\GG(f),\quad
 1\leq j\leq n,\quad P\in\mathscr P,
\]
for which $\mathbf C_jg_P(x)>\delta$. By \eqref{e:testequiv} these
are precisely the candidates in \eqref{e:candidates}, and applying
the selection procedure of \S\ref{s:selection} to this entire collection
at once, we obtain a partition into trees $\mathbf T(K,Q)$ with tops
$(K,Q)\in\K_\delta$.

Fix one such top, writing $K=W_{j_K}(z)$ for some $z\in J\cap\GG(f)$,
and recall from \eqref{e:cover} that whenever $(W_b(x),P)$ belongs
to $\mathbf T(K,Q)$,
\[
 x\in W_b(x)\subseteq 3K,\qquad b\leq j_K.
\]
In particular, we may use the same spatial cube $3K$ and upper scale
index $j_K$ for every member of the tree, while the correction $S$
furnished by Lemma~\ref{l:phase} may vary from one member to the next.
Accordingly, we apply Proposition~\ref{p:small} to each of the functions
\[
 g_{Q+S}:=e(-Q-S)f,\qquad S\in\mathscr S_\delta,
\]
with spatial cube $3K$, upper scale index $j_K$, correlation height
$\delta$ and tail parameter 
\[ u_i:=A_\varepsilon(i+1), \qquad A_\varepsilon\geq1 \text{ sufficiently large}.\]
Here $R_{j_K}\leq\ell(3K)$ and $\GG(g_{Q+S})=\GG(f)$, and
since the proposition applies to arbitrary $g\in L^p(G)$, it is
immaterial whether $Q+S$ belongs to $\mathscr P$.

Denoting the resulting exceptional set by $\mathcal E_{i,K,Q,S}$,
we have by \eqref{e:exceptions}
\[
 \mathcal E_{i,K,Q,S}\subseteq 3K\cap\GG(f),\qquad
 |\mathcal E_{i,K,Q,S}|\lesssim\delta^{-1/2}e^{-cu_i}|3K|,
\]
and for each $x\in(3K\cap\GG(f))\setminus\mathcal E_{i,K,Q,S}$,
\eqref{e:small} yields the implication
\[
 \max_{a\leq j\leq b}\mathbf C_jg_{Q+S}(x)\leq3\delta
 \quad\Longrightarrow\quad
 V_{I_{a,b}}g_{Q+S}(x)\lesssim B_ru_i\delta^\eta
\]
\emph{simultaneously} for all $1\leq a\leq b\leq j_K$.

Letting $\mathcal E_i$ denote the union of these exceptional sets
over the tops $(K,Q)\in\K_\delta$ and the corrections
$S\in\mathscr S_\delta$, we obtain from \eqref{e:pack}
\[
 |\mathcal E_i|
 \lesssim \delta^{-1/2}e^{-cu_i}|\mathscr S_\delta|
            \sum_{(K,Q)\in\K_\delta}|3K|
 \lesssim \delta^{-q'-1/2}|\mathscr S_\delta|e^{-cu_i}|J|.
\]
Since $\mathscr S_\delta=\{0\}$ on $\R^D$ and
$|\mathscr S_\delta|\lesssim 2^{Ci}$ on $\Z^D$ by Lemma~\ref{l:phase},
the cost of summing over both the tops and the corrections is at most polynomial in $\delta^{-1}$, so for sufficiently large $A_\epsilon$, consolidating
$\mathcal E:=\bigcup_{i\geq0}\mathcal E_i$, we bound
\[
 |\mathcal E|\leq\sum_{i\geq0}|\mathcal E_i|
 \leq C\sum_{i\geq0}2^{Ci}e^{-cA_\varepsilon(i+1)}|J|
 \leq\varepsilon|J|.
\]

Now fix $x\in(J\cap\GG(f))\setminus\mathcal E$ and $P\in\mathscr P$,
and suppose first that $\mathbf C_n g_P(x)=0$. Since every box in
$W_j(x)$ is also a box in $W_n(x)$, $\mathbf C_j g_P(x)=0$ for all
$j\leq n$ by \eqref{e:test}, so letting $\delta\downarrow0$ in
\eqref{e:gain} exhibits zero variation on each $I_j$, and hence on
$I_{1,n}$ since consecutive intervals share an endpoint.

We may therefore assume that $\mathbf C_n g_P(x)>0$, in which case,
since $\mathbf C_k g_P(x)\leq M_{\text{HL}}f(x)\leq M_qf(x)\leq1$
for all $k$, the sets
\[
 \Big\{1 \leq j \leq n :\delta<\max_{j\leq k\leq n}\mathbf C_k g_P(x)
 \leq2\delta\Big\},\qquad \delta=2^{-i},\quad i\geq0,
\]
partition $[1,n]$. The point of pigeonholing in this fashion is that
the maximum is non-increasing in $j$, so each $\delta$ determines
at most one interval $[a,b]$. Moreover, at $j=b$ the maximum must be
attained at $b$ itself, since any larger index attaining it would
belong to the same interval. Thus, by \eqref{e:testequiv},
\begin{equation}\label{e:ends}
 \mathbf C_jg_P(x)\leq2\delta\quad(a\leq j\leq b),\qquad
 P\in\Spec_\delta(f;W_b(x)).
\end{equation}

Fix one such $[a,b]$ and let $(K,Q)\in\K_\delta$ be the unique top
for which $(W_b(x),P)\in\mathbf T(K,Q)$; since Lemma~\ref{l:phase}
only produces an approximation on scales $j\leq b_*:=b-L_\delta$,
we first dispose of the last $L_\delta$ scales by a straightforward application of our single-scale estimates, since by \eqref{e:ends} and \eqref{e:gain} we have $V_{I_j}g_P(x)\lesssim\delta^{2\eta}$ for
each $a\leq j\leq b$. In particular, if $b_*<a$ the entire
variation on $I_{a,b}$ is $O(L_\delta\delta^{2\eta})$, while otherwise
\[
 V_{I_{a,b}}g_P(x)
 \leq V_{I_{a,b_*}}g_P(x)+\sum_{j=b_*+1}^b V_{I_j}g_P(x)
 \leq V_{I_{a,b_*}}g_P(x)+C L_\delta\delta^{2\eta}.
\]
In the more interesting case, when $a\leq b_*$, we use Lemma~\ref{l:phase} to choose
$S\in\mathscr S_\delta$ and $|\zeta|=1$ so that, writing $P_0=Q+S$,
\[
 v_j:=\|e(-P)-\zeta e(-P_0)\|_{L^\infty(W_j(x))},\qquad
 \sum_{j=a}^{b_*}v_j\leq\delta.
\]
To transfer the upper bound in \eqref{e:ends} to $g_{P_0}$, observe
that $|g_P-\zeta g_{P_0}|\leq v_j|f|$ on $W_j(x)$, so that for every
box $V\subseteq W_j(x)$ we have
\[
 \Big|\int_V g_{P_0}\Big|
 \leq \Big|\int_V g_P\Big|+v_j\int_{W_j(x)}|f|,
\]
which upon dividing by $|W_j(x)|$ and taking the supremum over $V$ yields the inequalities
\[
 \mathbf C_jg_{P_0}(x)
 \leq\mathbf C_jg_P(x)+v_j M_{\text{HL}}f(x)
 \leq2\delta+\delta=3\delta,\qquad a\leq j\leq b_*.
\]
Since $x\in3K$, $b_*\leq b\leq j_K$ and $x\notin\mathcal E_{i,K,Q,S}$,
the estimate we obtained for $g_{Q+S}$ at the outset applies
\emph{once to the entire interval}, yielding the upper bound
\[
 V_{I_{a,b_*}}g_{P_0}(x)\lesssim B_ru_i\delta^\eta.
\]

It is important here that the same $S$ and $\zeta$ work at every
scale, since we may now use the triangle inequality and \eqref{e:one}
to conclude that
\begin{align*}
 V_{I_{a,b_*}}g_P(x)
 &\leq V_{I_{a,b_*}}g_{P_0}(x)
       +\sum_{j=a}^{b_*}V_{I_j}(g_P-\zeta g_{P_0})(x)\\
 &\lesssim B_ru_i\delta^\eta
       +M_{\text{HL}}f(x)\sum_{j=a}^{b_*}v_j
 \lesssim B_ru_i\delta^\eta,
\end{align*}
where we used $C_{R_j}(x)\subseteq W_j(x)$ and
$\delta\leq B_ru_i\delta^\eta$; adding back the last scales, we
obtain in either case
\begin{equation}\label{e:block}
 V_{I_{a,b}}g_P(x)\lesssim L_\delta\delta^{2\eta}+B_ru_i\delta^\eta.
\end{equation}

Finally, the intervals of radii $I_{a,b}=[R_{a-1},R_b]$ corresponding
to the above partition of $[1,n]$ cover $[1,R_n]$ and meet at their
endpoints, so we may split increments as before. Since each dyadic
$\delta$ occurs at most once and $L_{2^{-i}}\lesssim d_G(i+1)$ by
\eqref{e:phasegap}, we sum \eqref{e:block} to bound
\begin{align*}
 V_{I_{1,n}}g_P(x)
 &\leq\sum_{[a,b]}V_{I_{a,b}}g_P(x)\\
 &\lesssim_\varepsilon \sum_{i\geq0}(i+1)
 \big(d_G2^{-2\eta i}+B_r2^{-\eta i}\big)
 \lesssim_\varepsilon\Lambda_G,
\end{align*}
where $d_G$ and $\Lambda_G$ are as in \eqref{e:cost}. Since
$\mathcal E$ was chosen independently of $P$, we may take the
maximum over $P\in\mathscr P$ without enlarging the exceptional
set, proving \eqref{e:local}.
\end{proof}

We can now quickly conclude the proof of Proposition~\ref{p:goodlambda}, and 

\begin{proof}[Proof of Proposition~\ref{p:goodlambda}]
Fix $0<\varepsilon<1$. By \eqref{e:one}, $\{Tf>1\}$ has finite
measure, and on $\R^D$ it is open by continuity of the increments at fixed radii. For each maximal dyadic cube $J$ in this set, its
parent contains a point $z\in3J$ with $Tf(z)\leq1$, so applying
\eqref{e:localize} to each $g_P$ before maximizing allows us to bound, for $x\in J$,
\[
 Tf(x)\leq1+C_0M_qf(x)+\max_{P\in\mathscr P}V_{[1,h_J]}(g_P\one_{3J})(x).
\]
The last term vanishes if $h_J=1$; otherwise $h_J=R_n\leq\ell(J)$
for some $n\in\jj$, so $[1,h_J]=I_{1,n}$.

Set 
\[ s=(C_0+C_\varepsilon\Lambda_G)^{-1}\approx_\varepsilon\Lambda_G^{-1}\]
with $C_0,C_\varepsilon\geq1$. For $f_J=\frac{f\cdot \one_{3J}}{s}$ we have
\[
 e(-P)f_J= \frac{g_P\cdot \one_{3J}}{s},\qquad
 \{M_qf\leq s\}\subseteq\GG(f_J),
\]
since $M_q(f\one_{3J})\leq M_qf$, so applying \eqref{e:local} to $f_J$
yields the bound
\[ Tf(x)\leq1+s(C_0+C_\varepsilon\Lambda_G)=2\]
on $J\cap\{M_qf\leq s\}$ outside a set of measure at most
$\varepsilon|J|$, proving 
\[ |J\cap\{Tf>3,\,M_qf\leq s\}|\leq\varepsilon|J|;\]
a final sum over $J$ allows us to conclude
\[
 |\{Tf>3,\ M_qf\leq s\}|\leq\varepsilon\sum_J |J|
 =\varepsilon|\{Tf>1\}|,
\]
completing the proof.
\end{proof}

\appendix

\section{Weak \texorpdfstring{$L^2$}{L2} bounds for the ordinary variation}\label{s:ordinary}
\begin{proposition}\label{p:ordinary}
Let $F_t$ and $C_{F,M}$ be as in \eqref{e:operators}
and \eqref{e:kernelcost}. For $v\in L^2(G)$ and $2<r<\infty$, we have
\[
 \|\V^r(F_tv:1\leq t\leq M)\|_{L^{2,\infty}(G)}
 \lesssim_{D,\sigma} C_{F,M}B_r\|v\|_2
\]
uniformly in $M=2^N$ on both $\R^D$ and $\Z^D$.
\end{proposition}
We normalize $C_{F,M}\leq1$ and use the equivalent forms
\begin{equation}\label{e:weakforms}
 \|w\|_{L^{2,\infty}(G)}
 :=\sup_{\lambda>0}\lambda|\{|w|>\lambda\}|^{1/2}
 \approx\sup_{0<|E|<\infty}|E|^{-1/2}\int_E|w|.
\end{equation}
The dependence on $r$ enters only through the dyadic
averages in the following lemma.

\subsection{The dyadic martingale in \texorpdfstring{$D$}{D} dimensions}
For $j\in\Z$, with $j\geq0$ on the lattice, put
\[
 \D_j=\{2^j(m+[0,1)^D)\cap G:m\in\Z^D\},\qquad
 E_jv=\sum_{Q\in\D_j}\av{v}{Q}\one_Q .
\]
\begin{lemma}\label{l:binary}
For $v\in L^2(G)$ and $2<r<\infty$ we have
\[
 \|\V^r(E_jv:0\leq j\leq N)\|_{L^{2,\infty}(G)}
 \lesssim B_r\|v\|_2,\qquad B_r=1 + \sqrt{\log\frac r{r-2}} .
\]
\end{lemma}

\begin{proof}
By subadditivity we may assume that $v$ is real, and since the
averages in question may be computed separately on each $T\in\D_N$,
we fix one such $T$. Starting with $T$, we bisect every current box
in the first coordinate, then in the second, and so on through all
$D$ coordinates, repeating this cycle $N$ times. Writing $R_j(x)$
for the box containing $x$ after $j$ steps, put
\[
 M_j(x)=\av{v}{R_j(x)},\qquad 0\leq j\leq n:=DN.
\]
Since $M_{Dj}=E_{N-j}v$ on $T$ for $0\leq j\leq N$, and since
reversing the order preserves variation while passing to a
subsequence can only decrease it,
\[
 \V^r(E_jv:0\leq j\leq N)
 \leq\V^r(M_j:0\leq j\leq n)=:\V^r(M).
\]
Writing $d_j=M_j-M_{j-1}$ and $Q_j=\sum_{i=1}^j d_i^2$, with
$Q_0=0$, we have by orthogonality
\[
 \int_T Q_n=\int_T|M_n-M_0|^2\leq\int_T|v|^2.
\]

By homogeneity it suffices to bound the measure of the set where
$\V^r(M)>1$, and at each point $x$ of this set we choose a
partition $\pi=\pi(x)$ with $\sum_{s<t}|M_t-M_s|^r>1$, summing
over consecutive points. We may make the same choice throughout
each box at time $n$, since all the averages are constant there.
Putting $z_{s,t}=\min\{1,|M_t-M_s|\}$, we still have
$\sum_{s<t}z_{s,t}^r\geq1$, since either the sum is unchanged or
one truncated increment already contributes one.

Fix $K=K(r)\geq64$, and let
\begin{equation}\label{e:I}
 \mathcal I:=\mathcal I(\pi):=\big\{(s,t]:s,t\text{ consecutive in }\pi,\
 z_{s,t}^2\leq K(Q_t-Q_s)\big\}.
\end{equation}
Since $r>2$ and the intervals are disjoint, we have
\[
 \sum_{(s,t]\in\mathcal I}z_{s,t}^r
 \leq\sum_{(s,t]\in\mathcal I}z_{s,t}^2
 \leq K\sum_{(s,t]\in\mathcal I}(Q_t-Q_s)
 \leq KQ_n(x).
\]
We allow the factor $K$ in \eqref{e:I} because, at each fixed
scale, the estimate for the number of remaining intervals improves
\emph{exponentially} in $K$. Indeed, if $(s,t]$ lies outside
$\mathcal I$ and $a=2^{-k}$, $k\geq0$, is chosen so that
$a/2<z_{s,t}\leq a$, then
\[
 |M_t-M_s|>a/2,\qquad Q_t-Q_s<z_{s,t}^2/K\leq a^2/K.
\]

To see how rarely this occurs, fix a box $R$ at time $s$ and,
for $u,b>0$, let
\begin{equation}\label{e:ER}
 \mathcal E_R(u,b):=\big\{x\in R:\exists\,s<t\leq n,\
 |M_t(x)-M_s(x)|>u,\ Q_t(x)-Q_s(x)\leq b\big\}.
\end{equation}
With respect to normalized measure on $R$ and the filtration
generated by the successive bisections, the differences
$d_{s+1},\ldots,d_n$ are conditionally symmetric, since $d_j$
takes opposite values on the two children of each box at time
$j-1$. Applying de la Pe\~na's
inequality \cite[Theorem 6.1]{Pena} to these differences and to
their negatives, we obtain
\begin{equation}\label{e:binary-tail}
 |\mathcal E_R(u,b)|\leq 2e^{-u^2/(2b)}|R|.
\end{equation}
In particular, if we put
\[
 X_R:=\mathcal E_R(a/2,a^2/K),\qquad
 A_R:=\{x\in R:\V^r(M)(x)>1,\ s\in\pi(x)\},
\]
then $|X_R|\leq 2e^{-K/8}|R|$, whereas we would like to conclude
that $|X_R\cap A_R|\leq 2e^{-K/8}|A_R|$. The difficulty is that
in deciding whether to include $s$ in $\pi(x)$ we are free to
use the later averages $M_{s+1}(x),\ldots,M_n(x)$, so the points
of $A_R$ could \emph{all} belong to $\mathcal{E}_R$.

To get around this, for each $a$ we introduce the usual greedy
stopping times, starting at time zero and stopping again as soon
as the average differs by at least $h:=a/8$ from its value at the
preceding stop. Whether we stop at time $i$ depends only on
$M_0,\ldots,M_i$, and since these averages are constant on each
box at time $i$, we stop at $i$ either everywhere on that box
or nowhere on it.

Let $F_a(x)$ count those stops $i>0$ at $x$ for which
$x\in\mathcal E_{R_i(x)}(h,a^2/K)$. We claim that $F_a(x)$
dominates the number of intervals outside $\mathcal I$ with
$a/2<z_{s,t}\leq a$. To retain the bound on the quadratic
variation, we keep $t$ fixed and show that we can replace $s$
by the first stop $i$ after $s$ while still having $|M_t-M_i|>h$.

Indeed, since $K\geq64$, on each such interval we have
\[
 |M_t-M_s|>4h,\qquad
 \sum_{j=s+1}^t d_j^2=Q_t-Q_s\leq a^2/K\leq h^2,
\]
so that each individual step in $(s,t]$ has size at most $h$.
If $\ell$ denotes the last stop at or before $s$, there must
be a stop in $(s,t]$, since otherwise both $M_s$ and $M_t$
would lie within $h$ of $M_\ell$. If $i$ is the first such stop,
then
\begin{equation}\label{e:stopped}
 |M_i-M_s|
 \leq |d_i|+|M_{i-1}-M_\ell|+|M_\ell-M_s|<3h;
\end{equation}
on the other hand, since $|M_t-M_s|>4h$, it follows from \eqref{e:stopped} that
\[
 |M_t-M_i|>h,\qquad Q_t-Q_i\leq Q_t-Q_s\leq a^2/K.
\]
In particular $s<i<t$, and taking $t$ itself in \eqref{e:ER}
we see that $i$ is counted by $F_a(x)$; since disjoint intervals
have distinct first stops, the claim follows.

If $\mathcal S_a$ denotes the family of boxes on which we stop
at a positive time, then by \eqref{e:binary-tail}
\[
 \int_T F_a
 =\sum_{S\in\mathcal S_a}|\mathcal E_S(h,a^2/K)|
 \leq 2e^{-K/128}\sum_{S\in\mathcal S_a}|S|.
\]
To estimate the last sum, put $\tau_0=0$ and let $\tau_m(x)$
denote the $m$th positive stop at $x$, setting $\tau_m(x)=n$
if there are fewer than $m$ such stops. Since each actual stop
accounts for a change of at least $h$, we have
\begin{equation}\label{e:binary-stops}
 h^2\sum_{S\in\mathcal S_a}|S|
 \leq\sum_{m=1}^n\int_T|M_{\tau_m}-M_{\tau_{m-1}}|^2
 =\int_T Q_n\leq\int_T|v|^2.
\end{equation}
Indeed, writing
\[
 M_{\tau_m}-M_{\tau_{m-1}}
 =\sum_{j=1}^n d_j\one_{\{\tau_{m-1}<j\leq\tau_m\}},
\]
the summands are orthogonal since the indicator is determined
by $M_0,\ldots,M_{j-1}$, and for each $j$ exactly one of these
indicators is nonzero as $m$ varies. Inserting \eqref{e:binary-stops}
in the bound for $\int_T F_a$ and recalling that $h=a/8$, we obtain
\begin{equation}\label{e:binary-count}
 \int_T F_a\leq128\,e^{-K/128}a^{-2}\int_T|v|^2.
\end{equation}

The intervals in $\mathcal I$ contribute at most $KQ_n(x)$ to
the truncated sum, while the remaining intervals at scale $a$
contribute at most $a^r F_a(x)$, so that
\[
 \one_{\{\V^r(M)>1\}}\leq KQ_n+\sum_{k\geq0}2^{-kr}F_{2^{-k}}.
\]
Integrating over $T$ and using \eqref{e:binary-count}, we conclude that
\[
 |\{x\in T:\V^r(M)(x)>1\}|
 \leq\Big(K+128\,e^{-K/128}\sum_{k\geq0}2^{-k(r-2)}\Big)\int_T|v|^2.
\]
The geometric sum is comparable to $r/(r-2)$, while for
$K=200B_r^2$ we have $e^{-K/128}\leq(r-2)/r$. Thus the left-hand
side is $\lesssim B_r^2\int_T|v|^2$, and the desired bound follows
by summing over $T\in\D_N$ and appealing to homogeneity.
\end{proof}

\subsection{The averaging families}
We pass from Lemma~\ref{l:binary} to Proposition~\ref{p:ordinary}
as in Mirek, Stein, and Trojan \cite[Appendix~A]{MST}, recalling
the argument since we do not assume exact annular cancellation.

For any of the averages in \eqref{e:aver} with $P=0$, the square
function comparison of Jones, Rosenblatt, and Wierdl
\cite[Theorems~A$'$ and~C, \S5]{JRW} yields
\begin{equation}\label{e:haar}
 \sum_j\|(A_{2^j}-E_j)v\|_2^2\lesssim_D\|v\|_2^2,
\end{equation}
where $j\geq0$ on $\Z^D$ and $j\in\Z$ on $\R^D$.
Since $\V^r(z_j:j)\leq2\|(z_j)\|_{\ell^2}$ for $r\geq2$,
\eqref{e:haar} and Lemma~\ref{l:binary} settle the case of
dyadic radii without further loss in $r$.

For the short variations of both families, put
$\lambda=|\xi|_\infty$, taking $\xi\in[-1/2,1/2)^D$ on $\Z^D$,
and let $I=[s,t]$ run over the $2^m$ equal subintervals of $I_j$,
stopping at unit length on the lattice. Suppose $T_tv$ is
continuous in $t$ in the Euclidean case and that the multiplier
$b_t$ of $T_t$ satisfies, for $\lambda>0$ and some $\alpha>0$,
\begin{equation}\label{e:incrfreq}
 |b_t(\xi)-b_s(\xi)|\lesssim\min\{2^{-m},u_j\},\qquad
 u_j:=\min\{R_j\lambda,(R_j\lambda)^{-\alpha}\}.
\end{equation}
Since $\min\{2^{-m},u_j\}^2\leq 2^{-3m/2}u_j^{1/2}$ and
$\sum_j u_j^{1/2}\lesssim_\alpha1$, we obtain by the dyadic decomposition
in \cite[Lemma~2.1]{MST} and \cite[Lemma~2.1]{BMSW}, followed by
Plancherel,
\begin{equation}\label{e:chainsum}
 \Big(\sum_j\|V_j^2(T_\cdot v)\|_2^2\Big)^{1/2}
 \lesssim\sum_{m\geq0}\Big(\sum_{j,I}\|(T_t-T_s)v\|_2^2\Big)^{1/2}
 \lesssim_\alpha\sum_{m\geq0}2^{-m/4}\|v\|_2.
\end{equation}
For the multiplier $a_t$ of $A_t$ we have $|1-a_t|\lesssim t\lambda$,
while $|a_t|\lesssim(t\lambda)^{-1}$ by summing or integrating
in a coordinate attaining $\lambda$. Since $|a_t-a_s|\lesssim2^{-m}$
by the relative change of volume, \eqref{e:incrfreq} holds with
$\alpha=1$, and splitting increments at their first and last dyadic
radii proves Proposition~\ref{p:ordinary} for the averages.

\subsection{The singular integral}
Let $A_t$ denote the centered cube average, put $S=H_1-H_M$ and
$\widetilde c(t)=c(t)-c(1)$, and write
\[
 (H_t-H_M)v=A_t(Sv)-\widetilde c(t)A_tv+\mathcal R_tv,
\]
where the correction ensures that the kernel of $\mathcal R_t$
has mean zero. Since $\|\widetilde c\|_\infty+\V^r(\widetilde c)\leq2$
on $[1,M]$, the product inequality, the averaging case, and the
maximal theorem reduce matters to showing that
\begin{equation}\label{e:mollification}
 \|Sv\|_2+\|\V^2(\mathcal R_tv:1\leq t\leq M)\|_2\lesssim\|v\|_2.
\end{equation}

Writing $K_t(y)=k(y)\one_{\{t<|y|\leq M\}}$ and $m_t=\widehat K_t$,
we have by size
\[
 |m_t-m_1+\widetilde c(t)|
 =\Big|\int_{1<|y|\leq t}k(y)(1-e(-y\cdot\xi))\,dy\Big|
 \lesssim(t-1)\lambda.
\]
For $t\lambda\geq1$, choose $i$ with $|\xi_i|=\lambda$ and put
$h=(2\lambda)^{-1}e_i$, rounding the coefficient down on $\Z^D$.
Since $1/4\leq|h|\lambda\leq1/2$ and $2|h|\leq t$, by
\eqref{e:kernel} and the boundary layer estimate of \S\ref{s:one}
at $t$ and $M$ we obtain
\[
 |m_t|\lesssim\|K_t(\cdot+h)-K_t\|_1
 \lesssim (|h|/t)^\sigma+|h|/t+|h|/M
 \lesssim(t\lambda)^{-\sigma},
\]
cf.\ \cite[proof of (3.11)]{MSZKBoot}.
Taking $t=\min\{M,\lceil\lambda^{-1}\rceil\}$ for $\lambda>0$,
we have $(t-1)\lambda\leq1$ and either $t\lambda\geq1$ or $m_t=0$,
so $\|m_1\|_\infty\lesssim1$ and hence $\|Sv\|_2\lesssim\|v\|_2$.

Writing the multiplier of $\mathcal R_t$ as
\[
 \rho_t=m_t-a_t(m_1-\widetilde c(t))
 =(m_t-m_1+\widetilde c(t))+(1-a_t)(m_1-\widetilde c(t)),
\]
we obtain $|\rho_t|\lesssim\min\{t\lambda,(t\lambda)^{-\sigma}\}$
by using the first expression when $t\lambda\geq1$ and the
second otherwise.
Thus $\sum_{j=0}^N|\rho_{R_j}|^2\lesssim1$, so Plancherel controls
the dyadic $2$-variation. Since $|\rho_t-\rho_s|\lesssim2^{-m}$
by size and the boundary layer estimate, \eqref{e:incrfreq} holds
with $\alpha=\sigma$, and \eqref{e:chainsum} completes the proof
of \eqref{e:mollification}.

\section{Sharpness for the Hilbert transform on \texorpdfstring{$\Z$ and $\R$}{Z and R}}\label{s:hilbertsharp}

We show that the full dependence on $r$ in \eqref{e:disc} and
\eqref{e:cont} is already present in dimension one, at frequency zero
and along dyadic radii. We begin on $\Z$ with the truncations
\[
 H_t f(x)=\sum_{|n|>t}\frac{f(x-n)}{n},\qquad x\in\Z,\quad t\geq0.
\]

\begin{proposition}\label{p:hilbertsharp}
For $1<p<\infty$ and $2<r<\infty$,
\[
 \sup_{\|f\|_{\ell^p(\Z)}=1}
 \|\V^r(H_{2^j}f:j\geq0)\|_{\ell^p(\Z)}
 \approx_p B_r,\qquad B_r=1+\sqrt{\log\frac{r}{r-2}}.
\]
\end{proposition}
\begin{proof}
The upper bound follows from Theorem~\ref{t:main} since $k$ is odd.
For the lower bound it suffices to consider $r$ close to $2$, since
$(H_1-H_2)\one_{\{0\}}(2)=1/2$.

\headpar{The random walk.}
Following \cite[Remark~1.3]{ZKWeighted}, we take
\[
 N=N(r)=\big\lfloor\exp(1/(r-2))\big\rfloor,\qquad I=[0,2^N)\cap\Z .
\]
Writing $x=\sum_{\ell=1}^N b_\ell(x)2^{N-\ell}$ for $x\in I$,
where $b_\ell(x)\in\{0,1\}$, we put
\[
 \varepsilon_\ell(x)=2b_\ell(x)-1,\qquad
 g(x)=N^{-1/2}\sum_{\ell=1}^N\varepsilon_\ell(x),
\]
extending $g$ by zero. Since each binary string occurs exactly
once, the signs are independent and symmetric under normalized
counting measure on $I$, so by orthogonality and Khintchine's
inequality $\|g\|_2^2=|I|$ and $\|g\|_p\lesssim_p |I|^{1/p}$.

On each dyadic interval of length $2^{N-j}$ in $I$ the first
$j$ digits are fixed, since they specify $\lfloor x/2^{N-j}\rfloor$,
while the remaining digits vary freely, so
\[
 E_{N-j}g(x)=N^{-1/2}\sum_{\ell=1}^j\varepsilon_\ell(x),
 \qquad x\in I,\quad 0\leq j\leq N;
\]
since reversing the path preserves variation, it follows from
Lewko and Lewko \cite[Theorem~1]{LL} that, in probability on $I$,
\[
 \frac{\V^2(E_jg:0\leq j\leq N)^2}{2\log\log N}\longrightarrow1
 \qquad\text{as }r\downarrow2.
\]
As each partition has at most $N$ increments and
$N^{1/r-1/2}\geq\exp(-1/(2r))$, H\"older's inequality yields
\begin{equation}\label{e:walklower}
 \V^r(E_jg:0\leq j\leq N)
 \geq N^{1/r-1/2}\V^2(E_jg:0\leq j\leq N)
 \gtrsim\sqrt{\log\log N}\approx B_r
\end{equation}
on a subset of $I$ of measure $(1-o(1))|I|$.

\headpar{Passing to the Hilbert transform.}
We take $f=-\pi^{-2}H_0g$, so that $\|f\|_p\lesssim_p |I|^{1/p}$
by the discrete Hilbert transform inequality \cite{BK}.
To see why $H_tf$ approximates $A_tg := \frac{1}{t} \mathbf{1}_{[1,t]} * g$, write $m_t,a_t$ for the
multipliers of $H_t$ and $A_t$,
respectively. For $0<\xi<1$ put $\lambda=\min\{\xi,1-\xi\}$
and recall that
\[
 m_0(\xi)=i\pi(2\xi-1),\qquad
 1+\pi^{-2}m_0(\xi)^2=4\xi(1-\xi)\lesssim\lambda,
\]
so
\[ |m_t-m_0|+|1-a_t|\lesssim t\lambda, \qquad |m_t|+|a_t|\lesssim(t\lambda)^{-1}.\]
In particular,
\[
 |-\pi^{-2}m_tm_0-a_t|\lesssim\min\{t\lambda,(t\lambda)^{-1}\},
\]
so after squaring and summing over $t=2^j$, Plancherel and
\eqref{e:haar} yield
\begin{equation}\label{e:hilbertcompare}
 \sum_{j\geq0}\|H_{2^j}f-E_jg\|_2^2
 \lesssim \sum_{j\geq0}\|H_{2^j}f-A_{2^j}g\|_2^2+\|g\|_2^2
 \lesssim |I|,
\end{equation}
so 
\[ \V^r(H_{2^j}f-E_jg:0\leq j\leq N)\lesssim1\]
on at least
three quarters of $I$. Thus by \eqref{e:walklower}, for $r$
sufficiently close to $2$ we have
$\V^r(H_{2^j}f:0\leq j\leq N)\gtrsim B_r$ on at least half of
$I$, which proves the lower bound since $\|f\|_p\lesssim_p|I|^{1/p}$.
\end{proof}

\headpar{Passing from $\Z$ to $\R$.}
Write $H_t^\Z$ for the discrete truncations above and put
\[
 H_t^\R F(x)=\int_{|u|>t}F(x-u)\,\frac{du}{u},\qquad t>0 .
\]

\begin{corollary}\label{c:realhilbertsharp}
For $1<p<\infty$ and $2<r<\infty$,
\[
 \sup_{\|F\|_{L^p(\R)}=1}
 \|\V^r(H_{2^j}^\R F:j\geq0)\|_{L^p(\R)}
 \approx_p B_r .
\]
The same estimate holds for the variation over all $t>0$.
\end{corollary}
\begin{proof}
Since \eqref{e:cont} with $d=1$ and $P=0$ yields the upper bound
for all radii, by Proposition~\ref{p:hilbertsharp} it suffices to
show that $C_\Z\lesssim_p C_\R$, where $C_G$ denotes the $L^p(G)$
operator norm of $f\mapsto\V^r(H_{2^j}^G f:j\geq0)$.

Put $Jf(x)=f(\lfloor x\rfloor)$ and write $K_t$ for the kernel
of $H_t^\R$, so that $K_t(u)=t^{-1}K_1(u/t)$. For $0\leq s<1$
and integers $t\geq1$, the convolution kernel on $\Z$ of
\[ f\mapsto (H_t^\R Jf)(\cdot+s)-H_t^\Z f\]
has $\ell^1$ norm
\begin{equation}\label{e:stepcomparison}
 \sum_{n\in\Z}\Big|\int_{n+s-1}^{n+s}
 (K_t(u)-K_t(n))\,du\Big|
 \leq\V^1(K_t)=t^{-1}\V^1(K_1) \lesssim 1/t,
\end{equation}
which yields the bound
\[
 C_\Z\leq C_\R+8\sum_{j\geq0}2^{-j}
 \lesssim_p C_\R,
\]
where the last inequality follows since
$C_\R\geq\|H_1^\R-H_2^\R\|_{L^p\to L^p}>0$.
\end{proof}

\section{Dependence on the degree in the continuous inverse estimate}\label{s:degree}
We record a variant of \cite[Proposition~B.13]{BOOK} in which
the dependence on the degree is explicit. If $V$ is a box
contained in a cube $W\subset\R^D$ and $F\in\mathscr{P}_d$, then
\[
 \Big|\int_V e(F)\Big|>\rho|W|
 \quad\Longrightarrow\quad
 \ell(W)\|\nabla F\|_{L^\infty(W)}
 \leq (C_D/\rho)^d.
\]

By rescaling we may take $W=[0,1]^D$, and we fix a coordinate $i$.
On each slice of $V$ in this coordinate, $\partial_iF$ has at
most $d$ intervals of monotonicity, on each of which the condition
$|\partial_iF|>A$ cuts out at most two subintervals. Consequently,
by Fubini and van der Corput's lemma \cite[Lemma~B.1]{BOOK},
\[
 \rho<\Big|\int_V e(F)\Big|
 \leq |\{y\in V:|\partial_iF(y)|\leq A\}|+\frac{Cd}{A}.
\]
Taking $A=2Cd/\rho$, we see that each $\partial_iF$ is bounded
in modulus by $A$ on a set of measure at least $\rho/2$.
Since these polynomials have degree at most $d-1$, the multivariate
Remez inequality of Brudnyi and Ganzburg
\cite[(8) and Remark~2]{BG} yields
\[
 \|\nabla F\|_{L^\infty(W)}
 \leq \frac{C_Dd}{\rho}
 \Big(\frac{8D}{\rho}\Big)^{d-1}
 \leq \Big(\frac{C_D}{\rho}\Big)^d,
\]
as desired.

\end{document}